\documentclass[10pt]{amsart}

\usepackage{amsmath, amsthm, amssymb,amsfonts,accents}
\usepackage[initials, alphabetic]{amsrefs}
\usepackage[mathscr]{eucal}

\usepackage[colorlinks=true, linktoc=page, linkcolor=webgreen, citecolor=webgreen, urlcolor=webbrown]{hyperref}
\usepackage[dvipsnames]{xcolor}
\definecolor{webgreen}{rgb}{0,.4,0}
\definecolor{webbrown}{rgb}{.4,0,0}

\usepackage[utf8]{inputenc} 
\usepackage[T1]{fontenc} 

\usepackage{stmaryrd}
\SetSymbolFont{stmry}{bold}{U}{stmry}{m}{n}

\usepackage{mathtools}
\usepackage{verbatim}
\usepackage{tikz}
\usepackage{graphicx}
\usetikzlibrary{arrows}
\usepackage{tikz-cd}

\usepackage{enumitem}
\usepackage{stmaryrd}
\usepackage{thmtools}
\usepackage{geometry} 
\usepackage{float} 
\usepackage{wrapfig}

\usepackage{geometry}
\usepackage{setspace}
\newtheorem{theorem}{Theorem}[section]
\newtheorem{state}{Theorem}

\newtheorem{proposition}[theorem]{Proposition}
\newtheorem{lemma}[theorem]{Lemma}
\newtheorem{corollary}[theorem]{Corollary}

\theoremstyle{remark}
\newtheorem{Def}[theorem]{Definition}
\newtheorem{Rem}[theorem]{Remark}

\newtheorem{Not}[theorem]{Notation}

\newtheorem{Conj}[theorem]{Conjecture}

\theoremstyle{definition}
\newtheorem*{Ack}{Acknowledgements}
\newtheorem*{AI}{AI disclosure}

\numberwithin{equation}{section}

 \newenvironment{remark}
  {\pushQED{\qed}\Rem}
  {\popQED\endRem}
  
  \newenvironment{definition}
  {\pushQED{\qed}\Def}
  {\popQED\endDef}

  \newenvironment{notation}
  {\pushQED{\qed}\Not}
  {\popQED\endNot}
  
    \newenvironment{conjecture}
  {\pushQED{\qed}\Conj}
  {\popQED\endConj}

\makeatletter
\renewenvironment{proof}[1][\proofname]{\par
  \pushQED{\qed}%
  \normalfont \topsep6\p@\@plus6\p@\relax
  \trivlist
  \item[\hskip\labelsep
        \itshape
    #1\@addpunct{.}]\ignorespaces
}{%
  \popQED\endtrivlist\@endpefalse
}
\makeatother

\makeatletter
\def\figcaption{%
\H@refstepcounter{figure}%
\@dblarg{\@caption{figure}}}
\makeatother

\usepackage{datetime}
\renewcommand{\dateseparator}{, }
\newcommand{\todaymy}{\shortmonthname ~ {\the\day}\dateseparator \the\year}

\newcommand{\iu}{\imath}

\DeclareMathOperator{\GL}{GL}
\DeclareMathOperator{\PSL}{PSL}

\DeclareMathOperator{\U}{U}
\DeclareMathOperator{\SU}{SU}
\DeclareMathOperator{\OO}{O}
\DeclareMathOperator{\SO}{SO}

\DeclareMathOperator{\BSk}{BSk}

\DeclareMathOperator{\Eta}{H}
\DeclareMathOperator{\spe}{sp}
\DeclareMathOperator{\aff}{aff}

\DeclareMathOperator{\vdL}{vdL}
\DeclareMathOperator{\cd}{cdim}

\def\<{\langle}
\def\>{\rangle}

\def\F{\mathbb{F}}
\def\Z{\mathbb{Z}}

\def\C{\mathbb{C}}
\def\R{\mathbb{R}}
\def\Q{\mathscr{Q}}
\def\X{\mathscr{X}}
\def\Y{\mathscr{Y}}

\def\eps{\varepsilon}

\def\Ac{\mathscr{A}}

\def \heisr{\mathbb{H}_{\mathbb{R}}}
\def \heisz{\mathbb{H}_{\mathbb{Z}}}
\def \heisrz{\mathbb{H}_{r,\mathbb{Z}}}
\def \heis{\mathbb{H}}
\def\Sheis{\mathbb{SH}}
\def\SOheis{\mathbb{SOH}}
\def\SUheis{\mathbb{SUH}}

\def\torus{}\renewcommand{\torus}{\mathbb{T}}
\def\Wdaff{\mathfrak{S}_n^{\rm daff}}
\def\Waff{\mathfrak{S}_n^{\rm aff}}

\title[The $K(\pi,1)$ conjecture for double affine Artin groups of types $A$ and $C$]{The $K(\pi,1)$ conjecture for double affine Artin groups of types $A$ and $C$}
\author{Bogdan Ion} 
\address{Department of Mathematics, University of Pittsburgh, Pittsburgh, PA 15260}
\email{bion@pitt.edu}
\author{Eve Roller}
\address{Delta College, Department of Mathematics, Main Campus, University Center, MI 48710}
\email{everoller@delta.edu}
\date{Dec 7, 2026}

\begin{document}

\begin{abstract}
We prove van der Lek's $K(\pi,1)$ conjecture for the extended Coxeter groups of types $A^{(1)}_{n-1}$ and $C^{(1)}_n$, that is, for the double affine hyperplane arrangements of types $A$ and $C$. In type $A$, the regular orbit space is identified, up to homotopy, with the space of special configurations of $n$ points on the Heisenberg nilmanifold modulo gauge equivalence, a principal circle bundle over a configuration space of the torus. In type $C$, the Heisenberg manifold is replaced by the complement of a $4$-component Hopf link in $S^3$, fibered by the Hopf fibration over the sphere with four points removed, and the regular orbit space is homotopy equivalent to the product of a circle with the space of configurations of $n$ points on this punctured sphere. As consequences, the double affine Artin groups of these types are torsion free, have cohomological dimension equal to the rank plus one, have infinite cyclic center, and have solvable word problem. This answers for these groups the analogues of the four basic questions on Artin-Tits groups singled out by Godelle and Paris.  In type $C$, the double affine Artin group  embeds in the product of $\mathbb{Z}$ with the Artin braid group on $n+3$ strands, and is therefore linear. We also identify the regular orbit spaces with K.~Saito's elliptic discriminant complements of types $A^{(1,1)}_{n-1}$ and $C^{(1,1)}_n$, answering for these types Saito's question of whether such complements are $K(\pi,1)$.
\end{abstract}

\maketitle 

\section{Introduction}

\subsection{} A conjecture credited to Arnol'd, Brieskorn, Pham, and Thom (probably going back to the 1960's) states that the regular orbit space associated to a Coxeter group is $K(\pi, 1)$ (i.e. aspherical). For finite Coxeter groups the conjecture was proved in \cite{Del}. For affine Coxeter groups the conjecture was proved in \cite{PaoSal}; for many classes of affine Coxeter groups the conjecture was proved earlier \cites{CMS, CD, Oko}. A proof of the $K(\pi,1)$ conjecture for all Coxeter groups of finite rank has recently been announced in a preprint whose main result is formalized in Lean \cite{OAI-Artin}.

Van der Lek \cite{lek-thesis}*{Chapter IV, Conjecture 1.3}, working in the framework of Looijenga's invariant theory for generalized root systems \cite{Looij-gen}, conjectured that the regular orbit space associated to an \emph{extended Coxeter group} is also $K(\pi, 1)$. The affine Coxeter groups are the extended Coxeter groups associated to finite Coxeter groups; in this case van der Lek's conjecture follows from \cite{PaoSal}. The double affine Weyl groups are the extended Coxeter groups associated to affine Coxeter groups. Since the double affine Weyl groups are not Coxeter groups \cite{IS}*{Appendix B}, the result of \cite{OAI-Artin} does not cover the spaces considered here. 
Nor can it be transferred through the Coxeter-type presentation of \cite{IS}, which realizes the double affine Artin group as a quotient of the Artin group of a Coxeter diagram with three affine nodes, to which \cite{OAI-Artin} applies. The kernel is not central, since that Artin group has trivial center \cites{OAI-Artin, JS}; the complex obtained from its Salvetti complex by imposing the additional relations of \cite{IS}*{Definition 5.2} has nonzero Euler characteristic, so it is not aspherical, because the double affine Artin group has a central element of infinite order \cite{Got}; and the quotient map is not induced by an equivariant map of reflection representations, since the three affine nodes are pairwise joined by edges labeled $\infty$.

We prove van der Lek's conjecture for the double affine Weyl groups of types $A^{(1)}_{n-1}$, $n\geq 2$, and $C^{(1)}_n$, $n\geq 1$. These are the first cases of van der Lek's conjecture beyond the affine case. Our argument is akin to the approach in \cite{Oko} that proved the $K(\pi,1)$ conjecture for the affine hyperplane arrangements of types $A_n$ and $C_n$.

\subsection{}
We denote by $X^{\vdL}$ and $X^{\vdL}_C$ the regular orbit spaces associated to the extended Coxeter groups of types $A_{n-1}^{(1)}$ and $C^{(1)}_n$. Their fundamental groups are the double affine Artin groups $\Ac_n$ of type $\PSL_n$ and $\Ac^C_n$ of type $C^{(1)}_n$. We refer to \S\ref{sec: ros} and \S\ref{sec: type C} for the detailed definitions.
\begin{state}\label{state-A}
The spaces $X^{\vdL}$ and $X^{\vdL}_C$ are $K(\pi,1)$.
\end{state}
One of the main conjectures of Artin-Tits groups (see, e.g. \cite{GP}) is the description of their center, which is expected to be trivial if the Artin group is not spherical. It is known that the $K(\pi, 1)$ conjecture for Artin-Tits groups implies the center conjecture \cite{JS}. For the double affine Artin groups, the topological models behind Theorem \ref{state-A} identify the center of $\Ac_n$ as the infinite cyclic group generated by the central element $q$ in Theorem \ref{thm: daag}. The same holds for $\Ac^C_n$, with the generator of the center corresponding to $q^{1/2}$.
\begin{state}\label{state-B}
The double affine Artin groups $\Ac_n$ and $\Ac^C_n$ are torsion free, have cohomological dimensions
$$\cd\Ac_n=n\quad\text{and}\quad\cd\Ac^C_n=n+1,$$
and have infinite cyclic centers. Moreover, $\Ac^C_n\cong\pi_1(\U_n(\Sigma))\times\Z$.
\end{state}
In type $A$, the proof of Theorem \ref{state-A} is based on the identification, up to homotopy, of $X^{\vdL}$ with the space $\SU_n^g(\heis)$ of special configurations of $n$ points on the Heisenberg manifold $\heis$ modulo gauge equivalence (Propositions \ref{prop: vdL-(1,1)} and \ref{prop: SU-(1,1)}). In type $C$, the Heisenberg manifold is replaced by the complement $N$ of a $4$-component Hopf link in $S^3$, fibered by the Hopf fibration over the sphere $\Sigma$ with four points removed. The space $X^{\vdL}_C$ has the homotopy type of the space of configurations of $n$ points lying in distinct fibers of $N$, modulo gauge equivalence, and this space is homeomorphic to $\U_n(\Sigma)\times S^1$ (Proposition \ref{prop: vdL-C} and Proposition \ref{prop: AC}). This allows for the identification of the integer group cohomology of $\Ac_n$ and $\Ac^C_n$ with the integer cohomology of these configuration spaces. Together with their fibrations over configuration spaces of points on the torus and on $\Sigma$, this gives Theorem \ref{state-B}.

\subsection{} The fibrations used in the proof of Theorem \ref{state-B} also give a solution of the word problem.
\begin{state}\label{state-C}
The double affine Artin groups $\Ac_n$, $n\geq 2$, and $\Ac^C_n$, $n\geq 1$, have solvable word problem.
\end{state}
For the braid groups and, more generally, for the Artin groups of finite type, the word problem is solved through the use of the relationship between the group and the positive monoid defined by the same generators and relations \cites{Gar, Del}. The property that plays the key role is the fact that the monoid embeds in the group. This approach does not apply to the presentations of $\Ac_n$ that we consider, since their positive monoids are not cancellative (Remark \ref{rem: NC} and Remark \ref{rem: wp-monoid}). Instead, we use the short exact sequences of fundamental groups induced by the fibrations that connect the various configuration spaces that we consider. In type $C$, the identification of $\Sigma$ with the complement of three points in $\C$ embeds $\pi_1(\U_n(\Sigma))$ in the Artin braid group on $n+3$ strands, so that $\Ac^C_n$ is a subgroup of $\pi_1(\U_{n+3}(\C))\times\Z$. Garside's algorithm then solves the word problem for $\Ac^C_n$ directly, and $\Ac^C_n$ is linear by \cites{Big, Kra} (Remark \ref{rem: wp-typeC}). In type $A$, $\Ac_2\cong\Ac^C_1$ is linear, but for $n\geq 3$ it is not known whether $\Ac_n$ is linear; its linearity would imply the linearity of the braid group of the torus on $n$ strands, which is open (Remark \ref{rem: linear-A}).

Godelle and Paris \cite{GP} single out four basic questions on Artin-Tits groups, concerning torsion, the center, the word problem, and the $K(\pi,1)$ property, which they formulate as Conjectures A--D, and they point to the Artin-Tits groups of affine type as a challenging case. For these groups, Conjectures A--C were proved by McCammond and Sulway \cite{McS}, and Conjecture D by Paolini and Salvetti \cite{PaoSal}. The double affine Artin groups are not associated to Coxeter groups \cite{IS}*{Appendix B}, but Theorems \ref{state-A}, \ref{state-B}, and \ref{state-C} answer the analogues of all four questions for the double affine Artin groups of types $A^{(1)}_{n-1}$ and $C^{(1)}_n$.

\subsection{}  The point of view that relates $X^{\vdL}$ and $X^{\vdL}_C$ to the complement of an elliptic arrangement applies to all affine root systems, including the twisted ones. Let $R$ be a finite irreducible root system with Weyl group $W$ and coroot lattice $Q^\vee$. 
Each root $\alpha$ defines a morphism $\alpha_\torus\colon \torus\otimes_\Z Q^\vee\to \torus$, and the elliptic arrangement of $R$ consists of the subtori $\ker\alpha_\torus$, $\alpha\in R$.  We denote its complement by $M_R(\torus)$, and by $X^{\vdL}_R$ the regular orbit space of the extended Coxeter group associated to the affine Weyl group of type $R^{(1)}$. Then $X^{\vdL}_R$ has the homotopy type of the quotient of a principal circle bundle over $M_R(\torus)$ by a free action of $W$ (Remark \ref{rem: general-types}). In particular, $X^{\vdL}_R$ and $M_R(\torus)$ have isomorphic homotopy groups in degrees $k\geq 2$, and $X^{\vdL}_R$ is $K(\pi,1)$ if and only if $M_R(\torus)$ is aspherical. The same holds for twisted affine root systems, with $M_R(\torus)$ replaced by the complement of an arrangement of codimension-one subtori, and their translates, in a complex torus.  In type $A_{n-1}$, $M_R(\torus)$ is the space of ordered configurations of $n$ points of $\torus$ with sum zero; in type $C_n$, it is the space of ordered configurations of $n$ points of $\torus\setminus \torus[2]$ lying in distinct orbits of $z\mapsto -z$. 
In general, $X^{\vdL}_R$ carries a circle action with finite isotropy whose orbit space is $W\backslash M_R(\torus)$. The quotient map is a principal circle bundle exactly in types $A$ and $C$, and has exceptional fibers in all other types.

\subsection{}
The double affine Weyl groups of types $A^{(1)}_{n-1}$ and $C^{(1)}_n$ are also the extended Weyl groups of K.~Saito's marked extended affine root systems of types $A^{(1,1)}_{n-1}$ and $C^{(1,1)}_n$ \cites{Saito-EARS1, Saito-EARS2}, and $X^{\vdL}$ and $X^{\vdL}_C$ are biholomorphic to the corresponding complements of the discriminant in the spectrum of the ring of invariant theta functions (Propositions \ref{prop: saito} and \ref{prop: saito-C}). These spaces should be distinguished from the regular orbit spaces of the elliptic Weyl groups themselves, over which the discriminant complements are principal $\C^*$-bundles. In type $A$, the regular orbit space of the elliptic Weyl group is the space of special configurations of $n$ points on an elliptic curve; in type $C$, it is the space of configurations of $n$ points on the sphere with four points removed \cite{DM}*{Lemma 1.8}. They should also be distinguished from the discriminant complements of simply elliptic hypersurface singularities, which correspond to the elliptic root systems of types $E^{(1,1)}_\ell$, $\ell=6,7,8$.
Theorem \ref{state-A} therefore answers, in types $A^{(1,1)}_{n-1}$ and $C^{(1,1)}_n$, the question raised by Saito \cites{Saito-OWR, Saito-NC} of whether elliptic discriminant complements are $K(\pi,1)$; to our knowledge, these are the first elliptic discriminant complements shown to be aspherical. 

As already noted, the monoid defined by van der Lek's positive presentation of $\Ac_n$ is not cancellative. The same is true for the elliptic Artin monoid of type $A^{(1,1)}_2$ defined by the homogeneous relations of \cites{Yam00, SS09}. This monoid carries non-cancellative twins in the sense of \cite{Saito-NC}, and since $X^{\vdL}$ is aspherical, the second homotopy classes that Saito associates with them vanish (Remark \ref{rem: NC}). For the discriminant complements of the simply elliptic hypersurface singularities, whose elliptic root systems are of type $E^{(1,1)}_\ell$, $\ell=6,7,8$, asphericity is known conditionally on Allcock's conjecture that the universal branched cover of $\C^m$ over the mirrors of a finite Coxeter group is CAT(0) \cite{All-sing}. The case $n=5$ does arise from a singularity: $A^{(1,1)}_4$ is the elliptic root system of the simple elliptic singularity of degree $5$, the cone over an elliptic normal quintic in $\mathbb P^4$, which is Gorenstein of codimension $3$ but not a complete intersection \cites{Pin74, Mer82}. Combined with M\'erindol's description of its semi-universal deformation, our results show unconditionally that its discriminant complement is $K(\pi,1)$ (Corollary \ref{cor: degree5}).

\subsection{}
The $K(\pi,1)$ property for $\SU_n^g(\heis)$, and in fact for all spaces $\SU_n(\heis_r)$ of special configurations of $n$ points on the $r$-Heisenberg manifold $\heis_r$, $r\geq 1$, and all spaces $\SU_n^g(\heis_r)$ of special configurations of $n$ points on $\heis_r$ under gauge equivalence, is a consequence of the fact that they are $(S^1)^n$-fibrations (for special configurations) or $S^1$-principal fibrations (for special configurations modulo gauge equivalence) over the space $\SU_n(\torus)$ of special configurations of $n$ points on the torus $\torus$, which is aspherical. In type $C$, the corresponding spaces $\U^C_n(\heis_r)$ and $\U^{C,g}_n(\heis_r)$ are obtained from configurations of points on $\heis_r$ by dividing by permutations and sign changes (Theorem \ref{thm: X-kpi1-C}). The identification between $X^{\vdL}$ and $\SU_n^g(\heis)$ can be used to obtain presentations of the fundamental groups of $\SU_n(\heis_r)$ and $\SU_n^g(\heis_r)$ based on known presentations of $\Ac_n$ (Remark \ref{rem: presentations}).

\subsection{} To offer some intuition on the structure of the spaces $\SU_n^g(\heis_r)$, we point out that $\SU_2^g(\heis_r)$ is a Seifert manifold that can be identified with the complement of a 4-component link (more precisely, 4 Seifert fibers) in the lens space $L(r,1)$ (Proposition \ref{prop: SU2}). For $r=1$, we identify this link as the positive 4-component Hopf link (denoted by $R_1^{4*}$ in \cite{CP}) in the standard Hopf fibration (Remark \ref{rem: 4-link}). Since $C_1=A_1$, its complement is the space $N$ above, and it is also, up to homotopy, the space $X^{\vdL}_C$ for $n=1$.


\begin{Ack}
The results in \S\ref{sec: heis} are part of the second author's  PhD dissertation \cite{R-thesis} at the University of Pittsburgh.  BI thanks Jingyin Huang for a helpful conversation and the suggestion to study the word problem. The work of BI was partially supported by  the  Simons Foundation grant 420882.
\end{Ack}

\section{Notation}

\subsection{} We will use the notation $\iu=\sqrt{-1}$. The unit element of a group  will generally be denoted by $1$. We will abuse notation and simply write $1$ for the trivial group $\{1\}$. The symmetric group of degree $n$ is denoted by $\mathfrak{S}_n$.

\subsection{} We denote $S^1=\R/\Z$, $\torus=\R^2/\Z^2$. We consider $S^1$ and $\torus$ as oriented manifolds, with the orientation inherited from the standard orientation of $\R$ and, respectively, $\R^2$.


\section{Spaces of regular orbits}\label{sec: ros}

\subsection{} We refer to \cite{Hum} for a general exposition of Coxeter groups and their properties. Let $W$ be a Coxeter group, $V$ be its (real) reflection representation, and $\mathring{I} \subseteq V$ be the interior of a Tits cone (corresponding to a choice of Weyl chamber). The group $W$ acts diagonally on $V+\iu \mathring{I}\subseteq V\otimes_\R \C$. The points with non-trivial stabilizer form a union of complex hyperplanes; their complement is denoted by $Y$. The group $W$ acts properly discontinuously on $Y$; the space $X=W\backslash Y$ of $W$-orbits on $Y$ is called the \emph{ regular orbit space} associated to $W$. In important instances, the regular space appears as the complement of the discriminant in the base of the semi-universal deformation
 of a singularity which has monodromy group $W$. 


\subsection{} Fix $n\geq 2$. Following \cite{lek-thesis}, we describe the regular orbit space associated to the extended Coxeter group of type $A^{(1)}_{n-1}$.  Let $V\subset \R^n$ be the subspace consisting of vectors with sum of coordinates equal to $0$. We denote by $\eps_k$, $1\leq k\leq n$ the standard basis of $\R^n$ and by $(\cdot,\cdot)$ the standard scalar product. A basis of $V$ is given by $\alpha_k=-\eps_k+ \eps_{k+1}$, $1\leq k\leq n-1$.  

Let  $V^{\aff}=V\oplus  \R^{2}$; we denote the elements of the standard basis of $\R^2$ by $\delta$ and $\Lambda_0$, and we write $V^{\aff}=V\oplus  \R\delta\oplus \R\Lambda_0$. We extend the Euclidean scalar product on $V$ to a non-degenerate symmetric bilinear form on $V^{\aff}$ as follows: $V$ and $\R\delta\oplus \R\Lambda_0$ are orthogonal, $(\delta,\delta)=(\Lambda_0,\Lambda_0)=0$, and $(\delta,\Lambda_0)=1$.  We denote $\alpha_0=\delta+\eps_1-\eps_{n}$. 

Let $R^{\aff, {\rm re}}=\{\eps_k-\eps_j+r\delta~|~1\leq k\neq j\leq n,~r\in \Z\}$ and $R^{\aff, {\rm im}}=\{r\delta~|~r\in \Z, ~r\neq 0\}\subset V^{\aff}$.  The set $R^{\aff}=R^{\aff, {\rm re}}\cup R^{\aff, {\rm im}}$ is a realization of the affine root system of type $A^{(1)}_{n-1}$, and $\{\alpha_k~|~0\leq k< n\}$ is a basis of $R^{\aff}$;  $R^{\aff, {\rm re}}$ and $R^{\aff, {\rm im}}$ are subsets of real and, respectively, imaginary roots in $R^{\aff}$.  The set $R=\{\eps_k-\eps_j~|~1\leq k\neq j\leq n\}\subset V$ is a realization of the finite root system of type $A_{n-1}$ and $\{\alpha_k~|~1\leq k< n\}$ is a basis of $R$. The highest root in $R$ is 
\begin{equation}
\theta=-\eps_1+\eps_n=\alpha_1+\cdots+\alpha_{n-1}.
\end{equation}
 The root lattice $Q$ of $R$ is the (full rank) sub-lattice of $V$ spanned by $R$; we have $Q=V\cap \Z^n$. The root lattice $Q^{\aff}$ of $R^{\aff}$ is the (full rank) sub-lattice of $V\oplus \R\delta$ spanned by $R^{\aff, {\rm re}}$; we have $Q^{\aff}=Q\oplus \Z\delta$.


\subsection{} For $\alpha\in R^{\aff,{\rm re}}$, we denote by $\sigma_\alpha$ the orthogonal reflection of $V^{\aff}$ with respect to the hyperplane orthogonal on $\alpha$. The group $\mathfrak{S}_n^{\aff}$ generated by all $\sigma_\alpha$, $\alpha\in R^{\aff, {\rm re}}$ is the Weyl group of type $A_{n-1}^{(1)}$, also called the affine Weyl group of type $A_{n-1}$. The subgroup $\mathfrak{S}_n$ generated by $\sigma_\alpha$, $\alpha\in R$, the Weyl group of type $A_{n-1}$, is precisely the symmetric group; it acts on $V$ by permuting coordinates. The group $\mathfrak{S}_n$ is generated by the reflections $\sigma_k=\sigma_{\alpha_k}$, $1\leq k\leq n-1$; the group $\mathfrak{S}_n^{\aff}$ is generated by the reflections $\sigma_k=\sigma_{\alpha_k}$, $0\leq k\leq n-1$. It is known \cite{Kac}*{Proposition 6.5} that $\mathfrak{S}_n^{\aff}$ is the semidirect product of $\mathfrak{S}_n$ and $\{\lambda_\mu\}_{\mu\in Q}$  where $\lambda_\mu$ is the linear isomorphism of $V^{\aff}$ given by
\begin{equation}\label{eq: lambda_mu-formula}
\lambda_\mu(x)=x+(x,\delta)\mu -\left((x,\mu)+\frac{1}{2}|\mu|^2(x,\delta)\right)\delta.
\end{equation}
The interior of the Tits cone associated to $R^{\aff}$ is $\mathring{I}=V+\R\delta+\R_{>0}\Lambda_0 \subseteq V^{\aff}$.  Denote
\begin{equation}\label{eq: Omega-vdL}
\Omega^{\vdL}=V^{\aff}+\iu \mathring{I}\subseteq V^{\aff}\otimes_\R \C .
\end{equation}
The group $\mathfrak{S}_n^{\aff}$ acts diagonally on $\Omega^{\vdL}$.

\subsection{} The double affine Weyl group $\Wdaff$ of type $A_{n-1}$ is defined as the semidirect product of $\mathfrak{S}_n^{\aff}$ and $\{\tau_\beta\}_{\beta\in Q^{\aff}}$. It extends the action of $\mathfrak{S}_n^{\aff}$ on $\Omega^{\vdL}$ by 
\begin{equation}
\tau_\beta(x)=x+\beta.
\end{equation}
The double affine Weyl group $\Wdaff$ is the \emph{extended Coxeter group} of type $A_{n-1}^{(1)}$ according to the terminology in \cite{lek-thesis}. It also allows a presentation as follows. 
\begin{definition}
Let $n\geq 2$. The discrete Heisenberg group $\Eta_n$ is the group generated by  two lattices $\{\lambda_\mu\}_{\mu\in Q}$, $\{\tau_\beta\}_{\beta\in Q}$ and an element $\tau_{\delta}$, which satisfy the following relations
\begin{subequations} 
 \begin{equation}\label{eq: Hn-commutator}
[\tau_\beta, \lambda_\mu]=\tau^{(\beta,\mu)}_{\delta},
 \end{equation}
 \begin{equation}\label{eq: Hn-central}
\tau_{\delta} \text{ is central}.
 \end{equation}
 \end{subequations}
\end{definition}
The group $\mathfrak{S}_n$ acts canonically  on each lattice. Together with the trivial action on $\tau_{\delta}$ this induces an action of $\mathfrak{S}_n$ on $\Eta_n$ by group morphisms. The double affine Weyl group $\Wdaff$ of type $A_{n-1}$ is the semidirect product $\mathfrak{S}_n\ltimes \Eta_n$. We note that each of the subgroups of $\Wdaff$ generated by  $\mathfrak{S}_n$ and either $\{\lambda_\mu\}_{\mu\in Q}$, or $\{\tau_\beta\}_{\beta\in Q}$ is isomorphic to the affine Weyl group of type $A_{n-1}$.

\subsection{}
Let $k \in \Z$ and $\beta \in R^{\aff, {\rm re}}$. The affine hyperplane $H_{\beta, k}$ is defined as
\begin{equation}\label{eq: H-beta-k}
H_{\beta, k}=\left\{v \in V^{\aff}~ \Bigg\vert~ (v, \beta)=k \right\}.
\end{equation}
The set of regular points of $\Omega^{\vdL}$ under the action of $\Wdaff$ is 
\begin{equation}\label{eq: Y-vdL}
Y^{\vdL}=\displaystyle \Omega^{\vdL} - \bigcup_{\stackrel{k,h \in \Z}{\alpha \in R}} \left(H_{\alpha+h\delta, k}+\iu  H_{\alpha+h\delta, 0} \right).
\end{equation}
The group $\Wdaff$ acts properly discontinuously on $Y^{\vdL}$. Let $X^{\vdL}=\Wdaff\backslash Y^{\vdL}$ be the corresponding space of regular orbits. For this hyperplane arrangement van der Lek's conjecture is the following.
\begin{conjecture}\label{conj-vdL}
The space $X^{\vdL}$ is $K(\pi,1)$.
\end{conjecture}


\subsection{} 

 It will be convenient to work with a space  $\X$ introduced in an equivalent form in \cite{Ion}*{\S3.1} which is homotopy equivalent to $X^{\vdL}$. The details showing the homotopy equivalence of $\X$ and $X^{\vdL}$ are not provided in \cite{Ion}; we include the details here for the extended Coxeter arrangement of type $A_{n-1}^{(1)}$, noting that they apply, mutatis mutandis, to all double affine Weyl groups (see Remark \ref{rem: general-types}).

Following \cite{Ion}, we consider the following regular orbit space. Let  
\begin{equation}\label{eq: Omega(1,1)}
\Omega=(V+\iu V)\times \R.
\end{equation}
The following formulas define an action of the group $\Wdaff$ on  $\Omega$ 
\begin{subequations}\label{eq: actions}
\begin{equation}
\sigma_k(v_1+\iu v_2;u)= (\sigma_k(v_1)+\iu  \sigma_k(v_2); u), \quad 1\leq k<n;
\end{equation}
\begin{equation}\label{eq: tau_beta}
\tau_\beta(v_1+\iu v_2;u)=((v_1 +\beta)+\iu v_2;u +{\frac{1 }{2}(v_2,\beta)}), \quad \beta\in Q;
\end{equation}
\begin{equation}\label{eq: lambda_mu}
\lambda_\mu(v_1+\iu v_2;u)=(v_1+\iu (v_2+\mu);u {-\frac{1 }{2}(v_1,\mu)}), \quad \mu\in Q;
\end{equation}
\begin{equation}
\tau_{\delta}(v_1+\iu  v_2;u)=( v_1+\iu  v_2; u+1).
\end{equation}
\end{subequations}
Let $k \in \Z$ and $\beta \in R$. Recall the definition of the affine hyperplane $H_{\beta, k}\subset V^{\aff}$ in \eqref{eq: H-beta-k}. We will slightly abuse the notation and use $H_{\beta, k}$ to also refer to the affine hyperplane $H_{\beta, k}\cap V\subset V$. The set of regular points of $\Omega$ under the action of $\Wdaff$ is 
\begin{equation}\label{eq: Y}
\Y=\displaystyle \left(\left(V+\iu V\right) - \bigcup_{h,k \in \Z, \beta \in R} \left(H_{\beta, k}+\iu  H_{\beta, h} \right)\right)\times \R.
\end{equation}
The group $\Wdaff$ acts properly discontinuously on $\Y$. Let $\X=\Wdaff\backslash \Y$ be the corresponding space of regular orbits.


\begin{proposition}\label{prop: vdL-(1,1)}
The topological spaces $X^{\vdL}$ and  $\X$ have the same homotopy type.
\end{proposition}
\begin{proof}
By direct verification, the function
\begin{equation}
F: \Omega^{\vdL}\times [0,1] \to \Omega^{\vdL}, \quad F(x+\iu y,t)=\left(x-t\frac{(x, \delta)}{(y,\delta)}y\right) +\iu \left(1-t+t\frac{1}{(y,\delta)}\right)y,
\end{equation}
is a $\Wdaff$-equivariant strong deformation retraction onto $\Omega^{\vdL}_{0,1}=\{x+\iu y\in \Omega^{\vdL}~|~(x, \delta)=0, ~(y,\delta)=1\}$. Also, for any $\alpha\in R$ and $h,k\in \Z$ we have
\begin{equation}
F(z,t)\in H_{\alpha+h\delta,k}+\iu H_{\alpha+h\delta,0} \text{ iff } z\in H_{\alpha+h\delta,k}+\iu H_{\alpha+h\delta,0}.
\end{equation}
Therefore, $F$ restricts to a $\Wdaff$-equivariant strong deformation retract $F: Y^{\vdL}\times [0,1] \to Y^{\vdL}$ into $ Y^{\vdL}_{0,1}=\Omega^{\vdL}_{0,1}\cap Y^{\vdL}$. In particular, $X^{\vdL}$ and $X^{\vdL}_{0,1}=\Wdaff\backslash  Y^{\vdL}_{0,1}$ have the same homotopy type.

On the other hand, we define 
\begin{equation}
\varphi: \Omega^{\vdL}_{0,1}\to \Omega, \quad  \varphi\left((v_1+r_1\delta)+\iu (v_2+r_2\delta+\Lambda_0)\right)=\left(v_1 +\iu v_2; r_1+ \frac{1}{2}(v_1, v_2)\right) .
\end{equation}
Again, by direct verification, $\varphi$ is $\Wdaff$-equivariant and $$ \varphi(\Omega^{\vdL}_{0,1}\cap(H_{\alpha+h\delta,k}+\iu H_{\alpha+h\delta,0}))=\left(H_{\alpha,k}+\iu H_{\alpha,-h}\right)\times \R.
 $$
 Therefore, $\varphi$ restricts to a $\Wdaff$-equivariant map $\varphi: Y^{\vdL}_{0,1}\to \Y$. This descends to a trivial $\R$-bundle $\varphi: X^{\vdL}_{0,1}\to \X$. In particular, 
 $X^{\vdL}_{0,1}$ and $\X$ have the same homotopy type. In conclusion, $X^{\vdL}$ and $\X$ have the same homotopy type.
\end{proof}
\begin{remark}\label{rem: general-types}
The proof of Proposition \ref{prop: vdL-(1,1)} uses only the structure of the set of real roots, and it applies verbatim to an arbitrary irreducible affine root system $S$ which is the generality of \cite{Ion}*{\S3.1}. Moreover, the analogue of the Heisenberg group $\Eta_n$ acts freely on $\Y$, with quotient a principal circle bundle over the complement of the elliptic arrangement (or of its analogue for twisted $S$), and the finite Weyl group acts freely on this bundle with quotient $\X$. Since the fiber class maps to a central translation, which has infinite order, $\X$ and the complement of the elliptic arrangement have isomorphic homotopy groups in degrees $k\geq2$. 
\end{remark}

\subsection{}\label{sec: Artin}
The fundamental group of $\X$, denoted by $\Ac_{n}$, is called the double affine Artin group of type $\PSL_n$. The following description of $\Ac_{n}$ follows from  \cite{Ion}*{Theorem 3.3}, \cite{lek-thesis}*{\S3, Proposition 2.5} (and Proposition \ref{prop: vdL-(1,1)}). We use the following notation 
\begin{equation}
\Q_X=\{X_\beta~|~\beta\in Q\};
\end{equation}
$\Q_X$ is a commutative group isomorphic to $Q$.

\begin{theorem}\label{thm: daag}
The double affine Artin group $\Ac_{n}$ is the group generated by  $T_k$, $0\leq k\leq n-1$, the lattice $\Q_X$, and the element $q$ such that the following relations are satisfied
\begin{subequations}
 \begin{equation}
\begin{gathered}\label{eq: braid}
            T_kT_{j}T_k=T_{j}T_kT_{j}, \quad 0\leq j,  k\leq n-1,~ j-k \equiv \pm 1\bmod n, ~n\geq 3\\
            T_jT_k=T_kT_j, \quad 0\leq j, k\leq n-1,~ j-k \not \equiv \pm 1\bmod n,
\end{gathered}
\end{equation}
 \begin{equation}
 \begin{gathered}
            T_k X_{\alpha_{j}}=X_{\alpha_j} T_k, \quad 1\leq j, k\leq n-1,~ |j-k|\geq 2,\\
            T_k X_{\alpha_{k+1}} T_k=T_{k+1} X_{\alpha_k} T_{k+1}= X_{\alpha_{k+1}+\alpha_{k}},\quad 1 \leq k \leq n-2,
\end{gathered}
\end{equation}
        \begin{equation}
         \begin{gathered}\label{eq: affine-cross-rel}
         T_0 X_{\alpha_{j}}=X_{\alpha_j} T_0, \quad 2\leq j\leq n-2\\
            T_0 X_{\alpha_1} T_0=q^{-1} X_{\alpha_1-\theta},\quad 
            T_0 X_{\alpha_{n-1}}T_0=q^{-1}X_{\alpha_{n-1}-\theta}, ~n\geq 3,
            \end{gathered}
        \end{equation}
         \begin{equation}
            q \text{ is central.}
        \end{equation}
    \end{subequations}
\end{theorem}
It is convenient to use the notation $X_{k\delta+\beta}=q^{-k}X_\beta$ for $\beta\in Q$ and $k\in \Z$. For example, $X_{\alpha_0}=q^{-1}X_{-\theta}$. It is important to note that for $n\geq 3$ the elements $T_k$, $0\leq k\leq n-1$, are conjugate inside $\Ac_n$. The quotient map $\Ac_n\to\Wdaff$ is given by $T_k\mapsto\sigma_k$, $T_0\mapsto\tau_{-\theta}\sigma_1\cdots \sigma_{n-1}\cdots \sigma_1$, $X_\mu\mapsto\lambda_\mu$, and $q\mapsto\tau_{-\delta}$.



\section{Special configurations of points on the Heisenberg Manifold}\label{sec: heis}

\subsection{} The \emph{singular locus} of $\torus^n$ is defined as
$$\Delta_{\torus^n}=\left\{(a_1, \ldots, a_n)\in \torus^n ~|~ \text{ there exist } j \neq k \text{ such that } a_j= a_k  \right\}.$$
The group $\mathfrak{S}_n$ acts on $\torus^n$ by permuting the coordinates. The singular locus is precisely the set of points in $\torus^n$ with nontrivial stabilizer in $\mathfrak{S}_n$. 
A collection of $n$ points on $\torus$ are said to form a \emph{special configuration} if their sum is the identity element of $\torus=\R^2/\Z^2$. We denote by $\torus^n_{\spe}$ the subgroup of special configurations in $\torus^n$.
    \begin{definition} The space  $\OO_n(\torus)=\torus^n - \Delta_{\torus^n}$ is called the configuration space of $n$ ordered points on $\torus$. The space of \emph{special configurations of} $n$ \emph{ordered  points} on $\torus$ is defined as $\SO_n(\torus)=\torus^n_{\spe} - \Delta_{\torus^n}.$
    \end{definition}
The permutation action of $\mathfrak{S}_n$ on  $\OO_n(\torus)$ and $\SO_n(\torus)$ is free and properly discontinuous.
    \begin{definition}
    The space  $\U_n(\torus)=\mathfrak{S}_n\backslash \OO_n(\torus)$  is called the {configuration space} of $n$ (unordered) points on $\torus$.  
        The space of \emph{special configurations of $n$ points} on $\torus$  is defined as 
        $\SU_n(\torus)=\mathfrak{S}_n\backslash \SO_n(\torus)$.
    \end{definition}
    
\begin{remark}\label{rem: sc-torus}
The map $\torus\times \SO_n(\torus)\to \OO_n(\torus)$,  $(t,(s_1,\dots,s_n))\mapsto (t+s_1,\dots,t+s_n)$ is a finite cover with group of deck transformations $\torus[n]=\{t\in\torus~|~n\cdot t=0\}$. The space $\OO_n(\torus)$ is $K(\pi,1)$ by \cite{FN}*{Corollary 2.2}. In consequence, $\SO_n(\torus)$ and $\SU_n(\torus)$ are also $K(\pi,1)$.
\end{remark}

\subsection{}
The $3$-dimensional \emph{real Heisenberg group} $\heisr$ is the group of $3\times3$ real, upper triangular, unipotent matrices. The \emph{discrete Heisenberg group} $\heisz$ is the subgroup of $\heisr$ that consists of matrices with integer entries. To avoid writing down matrices, we employ the following notation. 
\begin{notation}\label{triple-notation}
    The triple $\<x,y;z\>$ refers to the matrix
    $\left[\begin{smallmatrix}
        1 & x & \frac{z+xy}{2}\\ 0 & 1 & y \\ 0 & 0 & 1
    \end{smallmatrix}\right]\in \heisr$.
\end{notation}
With this notation, the matrix multiplication takes the form
\begin{equation}
\<x_1,y_1;z_1\>\cdot \<x_2,y_2;z_2\> = \<x_1+x_2,y_1+y_2; z_1+z_2+ x_1y_2-x_2y_1\>,
\end{equation}
and $\heisz=\{\<x,y;z\>~|~x,y,z\in \Z, ~z\equiv xy \bmod2\}$; $\heisz$ thus corresponds to $\heis_{1,\Z}$ in the notation of \S\ref{sec: r-heis} and \cite{IR-heis}*{\S3.2}.
Denote  $a=\<1,0;0\>$, $b=\<0,1;0\>$, $c=\<0,0;2\>$. The group $\heisz$ is the group generated by $a$, $b$, and $c$, with the relations
\begin{subequations}
\begin{equation}
 [a,b]=c,
\end{equation}
\begin{equation}
c \text{ is central}.
\end{equation}
\end{subequations}
The center of $\heisr$ is $Z(\heisr)=\{\<0,0;z\>~|~z\in \R\}$ and $Z(\heisz)=\<c\>$.

The right action by multiplication of $\heisz$ on $\heisr$ is properly discontinuous. The \emph{Heisenberg manifold} $\heis$ is defined as the corresponding space of orbits  $\heisr/\heisz$. The Heisenberg group is one of the eight $3$-dimensional geometries (specifically, Nil) in Thurston's classification \cite{scott}. We denote $$[x,y;z] =\<x,y;z\>\heisz \in \heis.$$
Consider the standard  orientations of $\torus=\R^2/\Z^2$ and $S^1={\R/\Z}$. The orientation on $\heis$ is chosen so that it matches locally the standard orientation on $\torus\times S^1$.

\subsection{} 
The canonical group morphism $\pi_{\heisr}:\heisr\to \heisr/Z(\heisr) \to \torus$, $\<x,y;z\>\mapsto (x,y)$ descends to a differentiable map \begin{equation}\pi_{\heis}: \heis\to \torus.\end{equation} 
By construction, $\pi_\heis$ is a principal $S^1$-bundle,  hence a Seifert fibration over $\torus$; the $S^1$ action on $\heis$ is $$\gamma\cdot [x,y;z]=[x,y;z+2\gamma].$$
There are no exceptional fibers, and the Euler number is $1$. Since $\heisr$ is simply connected, the fundamental group $\pi_1(\heis)$ is isomorphic to $\heisz$. 


 \subsection{} 
We denote $\heis^{n,g}=\heis \times_{S^1}\heis\times_{S^1}\cdots\times_{S^1}\heis$ the balanced product, that is, the space of orbits for the gauge group  $(S^1)^n_{\spe}=\{(\gamma_1,\dots,\gamma_{n})\in (S^1)^n~|~\sum_i\gamma_i=0\}$ action on $\heis^n$ given by
$$(\gamma_1,\dots,\gamma_{n})\cdot ([x_1,y_1 ;z_1],\dots, [x_n,y_n ;z_n])= ([x_1,y_1 ;z_1+2\gamma_1], [x_2,y_2 ;z_2+2\gamma_2],\dots, [x_n,y_n ;z_n+2\gamma_{n}]).$$
We denote the image of  $(\<x_1,y_1;z_1\>,\dots,\<x_n,y_n;z_n\>)\in \heisr^{n}$ in $\heis^{n,g}$ by
\begin{equation}
[x_1,y_1; x_2, y_2; \dots ; x_{n-1}, y_{n-1}; x_{n}, y_{n};z_1+\cdots+z_n].
\end{equation}
The equivalence relation on $\heis^n$ whose equivalence classes are precisely the orbits of the $(S^1)^{n}_{\spe}$ action on $\heis^n$ is called gauge equivalence.

\subsection{}\label{sec: spaces}
The map $\pi_{\heis}:\heis\to \torus$ induces  a differentiable maps  $\pi_{\heis^{n}}:\heis^{n}\to \torus^n$ and  $\pi_{\heis^{n,g}}:\heis^{n,g}\to \torus^n$. 
The \emph{singular locus} of $\heis^n$ is defined as
\begin{equation}
\Delta_{\heis^n}=\pi_{\heis^n}^{-1}( \Delta_{\torus^n}).
\end{equation}
Points of $\heis^n$ not in the singular locus are called \emph{regular points}. We remark that $\Delta_{\heis^n}$ is stable under gauge equivalence; the \emph{singular locus} of $\heis^{n,g}$, denoted by $\Delta_{\heis^{n, g}}$, is the space of $(S^1)^{n}_{\spe}$ orbits on $\Delta_{\heis^n}$. The points in the complement of $\Delta_{\heis^{n,g}}$ are called \emph{regular points}.

 An element of  $\heis^{n,g}$  is said to be a \emph{special configuration} if its image under $\pi_{\heis^{n,g}}$ lies in $\torus^n_{\spe}$. We denote by $\heis_{\spe}^n$ and $\heis^{n,g}_{\spe}$,  the subspace of special configurations in $\heis^n$ and $\heis^{n,g}$, respectively.  
     \begin{definition}
     The space of \emph{special configurations of $n$ ordered points} on $\heis$  and  the space of \emph{special configurations of $n$ ordered  points} on $\heis$ \emph{modulo gauge equivalence} are defined, respectively,  as
 $$\SO_n(\heis)=\heis_{\spe}^{n} - \Delta_{\heis^n}\quad  \text{and} \quad \SO_n^g(\heis)=\heis^{n,g}_{\spe} - \Delta_{\heis^{n,g}}.$$ 
    \end{definition}
The permutation action of $\mathfrak{S}_n$ on $\SO_n(\heis)$ and on  $\SO_n^g(\heis)$ is free and properly discontinuous.
    \begin{definition}
        The space of special configurations of $n$ points on $\heis$ and the space of special configurations of $n$ points on $\heis$ modulo gauge equivalence  are defined as 
        $$\SU_n(\heis)=\mathfrak{S}_n\backslash \SO_n(\heis)\quad \text{and}\quad \SU_n^g(\heis)=\mathfrak{S}_n\backslash \SO_n^g(\heis).$$
    \end{definition}
    

\subsection{} \label{sec: les-heis-ng} The canonical map  $\SO_n(\heis)\to \SO_n(\torus) \to \SU_n(\torus) $ is a $\mathfrak{S}_n\ltimes (S^1)^n$-principal bundle, which implies that $\SU_n(\heis)\to \SU_n(\torus)$  is a $(S^1)^n$-fibration (see, e.g. \cite{IR-heis}*{Proposition 3.4}).  The corresponding  long exact sequence of homotopy groups collapses to 
\begin{equation}\label{ses special-1}
1 \to \pi_1((S^1)^n) \to \pi_1(\SU_n(\heis)) \to \pi_1(\SU_n(\torus)) \to 1
\end{equation}
The canonical map $\SU_n^g(\heis)\to \SU_n(\torus)$ is an $S^1$-principal bundle. The corresponding homotopy long exact sequence collapses to
\begin{equation}\label{ses special-2}
1 \to \pi_1(S^1) \to \pi_1(\SU_n^g(\heis)) \to \pi_1(\SU_n(\torus))\to 1
\end{equation}
\begin{proposition}\label{prop: Kpi1-heis-sg}
    The spaces $\SU_n(\heis)$ and  $\SU_n^g(\heis)$ are $K(\pi, 1)$.
\end{proposition}
\begin{proof}
Since a total space which is a fibration over an aspherical base with  aspherical fibre is itself aspherical, the claim follows from  \eqref{ses special-1},  \eqref{ses special-2}, and Remark \ref{rem: sc-torus}.
\end{proof}

\subsection{}\label{sec: r-heis}
Let $r\in \Z_{>0}$. The \emph{discrete $r$-Heisenberg group} $\heisrz$ is the subgroup of $\heisr$ that consists of matrices with $\frac{1}{r}\Z$ entries in top right corner, and $\Z$ entries everywhere else. More precisely, 
$$\heisrz=\{\< x,y;z\> ~|~ x,y, rz\in\Z,\ rz \equiv rxy \bmod2 \}$$
and it is generated by $a,b$, and the central element $c_r=\<0,0;\tfrac2r\>$ with the relation $[a,b]=c_r^{r}$.
The right action by multiplication of $\heisrz$ on $\heisr$ is properly discontinuous. The \emph{$r$-Heisenberg manifold} $\heis_r$ is defined as the space of orbits  $\heisr/\heisrz$. Since $\heisrz$ is  obtained from $\heisz$ by adjoining a central $r$-th root of $c$, the canonical map $\heis\to \heis_r$ is an $r$-fold cyclic cover whose group of deck transformation is generated by the map $[x,y;z]\to[x,y;z+\tfrac2r]$. 

\begin{remark}
The configuration spaces $\SU_n(\heis_r)$ and $\SU_n^g(\heis_r)$ are defined as in \S\ref{sec: spaces} with the gauge action 
$$(\gamma_1,\dots,\gamma_{n})\cdot ([x_1,y_1 ;z_1],\dots, [x_n,y_n ;z_n])= ([x_1,y_1 ;z_1+2\gamma_1/r], [x_2,y_2 ;z_2+2\gamma_2/r],\dots, [x_n,y_n ;z_n+2\gamma_{n}/r]).$$

The canonical map $\SU_n^g(\heis)\to \SU_n^g(\heis_r)$ is an $r$-fold cyclic cover whose group of deck transformations is generated by the map $$[x_1,y_1; \dots; x_n,y_n;z]\to[x_1,y_1; \dots; x_n,y_n; z+\tfrac2r].$$
The canonical map $\SU_n(\heis)\to \SU_n(\heis_r)$ is a cover of degree $r^n$. In particular, $\SU_n(\heis_r)$ and $\SU_n^g(\heis_r)$ are aspherical.
\end{remark}

\subsection{} We denote  $\heisr^{n,g}=\heisr \times_{Z(\heisr)}\cdots\times_{Z(\heisr)}\heisr$, which retains a group structure with component-wise multiplication. 
For $h_i=\<x_i,y_i;z_i\>\in \heisr$, $1\leq i\leq n$, we denote the element of $\heisr^{n,g}$ corresponding to $(h_1,\dots,h_n)$ by
\begin{equation}
\<x_1,y_1; x_2, y_2; \dots ; x_{n-1}, y_{n-1}; x_{n}, y_{n};z_1+\cdots+z_n\>.
\end{equation}
Let  $\Sheis^{n,g}_{\R}$ be the normal subgroup of $\heisr^{n,g}$ defined by
\begin{equation}\label{eq: elts}
\Sheis^{n,g}_{\R}=\left\{\<x_1,y_1; x_2, y_2; \dots ; x_{n-1}, y_{n-1}; x_{n}, y_{n};z\>~\Bigg|~\sum_{i=1}^nx_i=\sum_{i=1}^ny_i=0\right\}.
\end{equation}
We denote by $\heisz^{n,g}$ the image of $\heisz^n$ inside $\heisr^{n,g}$ and $\Sheis^{n,g}_{\Z}=\heisz^{n,g}\cap\Sheis^{n,g}_{\R}$. We remark that  the elements of $\Sheis^{n,g}_{\Z}$ are 
as in \eqref{eq: elts}  with $z,x_i,y_i\in \Z$ and satisfying $z\equiv \sum_{i=1}^n x_iy_i\bmod2$. In particular,
\begin{equation}
\Sheis^{2,g}_{\Z}=\left\{\<x,y; -x, -y; 2z\>~\Bigg|~x,y,z\in \Z\right\}.
\end{equation}
The right action by multiplication of $\Sheis^{n,g}_{\Z}$ on $\Sheis^{n,g}_{\R}$ is free and properly discontinuous; the space of orbits, which we denote by $\Sheis^{n,g}=\Sheis^{n,g}_{\R}/\Sheis^{n,g}_{\Z}$  is a manifold.

\subsection{}
The map $\pi_{\heisr}:\heisr\to \torus$ induces a group morphism $\pi_{\heisr^{n,g}}: \heisr^{n,g} \to \torus^n$. The subgroup $\Sheis^{n,g}_{\Z}$ is included into the kernel of  $\pi_{\heisr^{n,g}}$, therefore  $\pi_{\heisr^{n,g}}$ descends to a map
$$
\pi_{\Sheis^{n,g}}: \Sheis^{n,g}\to \torus^n.
$$
The singular locus of $\Sheis^{n,g}$ is defined as 
\begin{equation}
\Delta_{\Sheis^{n,g}}=\pi_{\Sheis^{n,g}}^{-1}(\Delta_{\torus^n}).
\end{equation}
The permutation group $\mathfrak{S}_n$ acts on $\heisr^{n,g}$ and $\Sheis^{n,g}_{\R}$ by group morphisms (by permuting the $\heisr$ factors), and it therefore descends to an action on $\Sheis^{n,g}$. The permutation action on $\SOheis^{n,g}=\Sheis^{n,g} - \Delta_{\Sheis^{n,g}}$ is free and properly discontinuous, and the space of orbits $\SUheis^{n,g}=\mathfrak{S}_n\backslash \SOheis^{n,g}$ is a manifold.

\subsection{}  \label{sec: SH}
The canonical map $\heisr\times\cdots\times\heisr\to \heis\times\cdots\times\heis$ descends to a differentiable map $\heisr^{n,g}\to \heis^{n,g}$, which restricts and co-restricts to a $\mathfrak{S}_n$-equivariant differentiable map $\Sheis^{n,g}_{\R}\to \heis^{n,g}_{\spe}$. The fibers of this map are precisely the left $\Sheis^{n,g}_{\Z}$ cosets of $\Sheis^{n,g}_{\R}$. In conclusion, $\Sheis^{n,g}$ and $\heis^{n,g}_{\spe}$,  $\SOheis^{n,g}$ and $\SO_n^g(\heis)$, and  $\SUheis^{n,g}$ and $\SU_n^g(\heis)$ are diffeomorphic.

\subsection{} We can now show that $\X$ is homeomorphic to the space of special configurations of $n$ points on $\heis$ modulo gauge equivalence.
\begin{proposition}\label{prop: SU-(1,1)}
The topological spaces $\X$ and $\SU_n^g(\heis)$ are homeomorphic.
\end{proposition}
\begin{proof}
 For $x\in V$ we denote by $x_k=(x,\eps_k)$, $1\leq k\leq n$, its Euclidean coordinates.
Then, $F^\prime:\Omega \to \Sheis^{n,g}_{\R}$ defined by 
$$F^\prime(x+\iu y; s)=\<x_1,y_1; x_2, y_2; \dots ; x_{n-1}, y_{n-1}; x_{n}, y_{n};2s\>,$$
is a homeomorphism. The function $f: \Eta_n\to \Sheis^{n,g}_{\Z}$ defined by  $f(h)=F^\prime(h\cdot (0;0))$ is a group isomorphism.  The map $F^\prime$ is equivariant, in the sense that $F^\prime(h \cdot (x+\iu y; s))=f(h)\cdot F^\prime( x+\iu y; s)$, for any $h\in \Eta_n$ and $(x+\iu y; s)\in \Omega$. Therefore, the map $G: \Omega \to \Sheis^{n,g}_{\R}$, defined as $F^\prime$ post-composed with the inverse map of $\Sheis^{n,g}_{\R}$, 
induces a homeomorphism between the space of $\Eta_n$ orbits on $\Omega$ (under the left action) and the space of $\Sheis^{n,g}_{\Z}$ orbits on $\Sheis^{n,g}_{\R}$ (under the right action); in other words, between $\Eta_n\!\!\backslash \Omega$ and $\Sheis^{n,g}$. Furthermore, this homeomorphism restricts and co-restricts to a homeomorphism between $\Eta_n\!\!\backslash  \Y$ and $\SOheis^{n,g}$. The homeomorphism is compatible with the $\mathfrak{S}_n$ permutation action on both sides. This implies that $\X=\mathfrak{S}_n\backslash(\Eta_n\!\!\backslash\Y)=\Wdaff\backslash \Y$ and $\SUheis^{n,g}$ are homeomorphic. Since $\SUheis^{n,g}$ and $\SU^g_n(\heis)$ are homeomorphic, we obtain that  $\X$ and $\SU^g_n(\heis)$ are homeomorphic.
\end{proof}
For $r\geq 1$, we denote by $\Ac_{n,r}$ the extension of $\Ac_n$ by a central element $\zeta$ such that $\zeta^r=q$; more precisely, $\Ac_{n,r}=(\Ac_n\times\<\zeta\>)/\< q\,\zeta^{-r}\>.$
\begin{corollary} \label{cor: fund-gr}
The fundamental groups $\pi_1(\SU_n^g(\heis_r))$ and $\pi_1(\SU_n(\torus))$ are isomorphic to $\Ac_{n,r}$ and,  respectively, $\Ac_{n}/\<q\>$. 
\end{corollary}
\begin{proof}
The $r$-fold cyclic cover  $\SU_n^g(\heis)\to \SU_n^g(\heis_r)$ makes $\Ac_n$ an index-$r$ subgroup in $\pi_1(\SU_n^g(\heis_r))$. The fibre loop $\zeta$ is central with $\zeta^r=q$.
The second isomorphism follows from the short exact sequence \eqref{ses special-2}.
\end{proof}

\begin{remark}\label{rem: presentations}
A presentation of $\Ac_{n,r}$ is given as in Theorem \ref{thm: daag} with $q$ replaced by $\zeta^r$ in \eqref{eq: affine-cross-rel}. From \eqref{ses special-2}, a presentation of $\pi_1(\SU_n(\torus))$ is given as in  Theorem \ref{thm: daag} with $q$ specialized to $1$. Using this presentation of $\pi_1(\SU_n(\torus))$, \eqref{ses special-1}, and \cite{holt2005handbook}*{Theorem 2.55}, one can obtain  a presentation for  $\pi_1(\SU_n(\heis_r))$. Moreover, the Coxeter-type presentation of $\Ac_n$ of \cite{IS}*{Definition 5.2, Theorem 5.19} can be used to derive Coxeter-type presentations of   $\pi_1(\SU_n(\torus))$, $\pi_1(\SU_n^g(\heis_r))$,  and $\pi_1(\SU_n(\heis_r))$. As it is sometimes useful in the double affine Hecke algebra literature, a presentation of $\Ac_n$ with generators $T_j$, $1\leq j\leq n-1$, two lattices $\Q_X$, $\Q_Y$, and a central element $q$ can be given by replacing the generator $T_0$ in Theorem \ref{thm: daag} with $Y_{-\theta} T_{\sigma_\theta}^{-1}$, where         $T_{\sigma_{\theta}} = T_1 \cdots T_{n-2} T_{n-1} T_{n-2} \cdots T_1$;  similar presentations (which we will not record here) can be given for $\pi_1(\SU_n(\torus))$ and $\pi_1(\SU_n(\heis_r))$ by routine algebraic work.
\end{remark}
\begin{remark}
The  HOMFLY skein algebras $\BSk_n^{\spe}(\heis_r)$ and $\BSk^{g,\spe}_n(\heis_r)$ are defined as  $\C[t^{\pm1}][\pi_1(\SU_n(\heis_r))]$ and, respectively, $\C[t^{\pm1}][\pi_1(\SU_n^g(\heis_r))]$  by the usual HOMFLY skein relations (see e.g. \cite{IR-heis}*{\S5}). From Corollary \ref{cor: fund-gr}  the skein algebra $\BSk^{g,\spe}_n(\heis_r)$ is isomorphic to the double affine Hecke algebra of type $\PSL_n$ extended by a central $r$-th root of $q$. As in \cite{IR-heis}*{Corollary 5.2} it can be proved that $\BSk_n^{\spe}(\heis_r)$ and $\BSk_n^{g,\spe}(\heis_r)$ are isomorphic.
\end{remark}
\subsection{} Our main result is the following.
\begin{theorem}\label{thm: X-kpi1}
The space $X^{\vdL}$  is $K(\pi,1)$.
\end{theorem}
\begin{proof}
By Proposition \ref{prop: vdL-(1,1)} and Proposition \ref{prop: SU-(1,1)} we have that $X^{\vdL}$ and  $\SU^g_n(\heis)$ have the same homotopy type, and by Proposition \ref{prop: Kpi1-heis-sg} $\SU^g_n(\heis)$ is $K(\pi,1)$.
\end{proof}

\begin{theorem}\label{cor: cd}
For $n\geq 2$ and $r\geq 1$ we have
$
\cd\Ac_n=\cd\Ac_{n,r}=n.
$
\end{theorem}
\begin{proof}
We use the following properties of the cohomological dimension of a group $G$ \cite{Brown}*{Ch.~VIII, Proposition~2.4}. If $H$ is a subgroup of $G$, then $\cd H\leq \cd G$, with equality if $\cd G<\infty$ and $H$ has finite index in $G$; if $1\to N\to G\to G/N\to 1$ is exact, then $\cd G\leq \cd N+\cd G/N$. Moreover, if $M$ is a closed aspherical manifold of dimension $m$, then $H^m(\pi_1(M);\F_2)\cong H^m(M;\F_2)\neq 0$, and therefore $\cd \pi_1(M)\geq m$.

All the spaces below are aspherical manifolds of finite dimension, so their fundamental groups have finite cohomological dimension. By Corollary \ref{cor: fund-gr}, $\Ac_n/\<q\>\cong\pi_1(\SU_n(\torus))$, and $\Ac_{n,r}\cong\pi_1(\SU_n^g(\heis_r))$ contains $\Ac_n\cong\pi_1(\SU_n^g(\heis))$ as a subgroup of index $r$. Moreover, $\pi_1(\SO_n(\torus))$ and $\pi_1(\SO_n^g(\heis))$ are subgroups of index $n!$ in $\pi_1(\SU_n(\torus))$ and $\pi_1(\SU_n^g(\heis))$, respectively. It is therefore enough to show that $\cd\pi_1(\SO_n(\torus))=n-1$ and $\cd\pi_1(\SO_n^g(\heis))=n$.

The homomorphism $\torus^n_{\spe}\to\torus^{n-1}$, $(s_1,\dots,s_n)\mapsto(s_2-s_1,\dots,s_n-s_1)$, is surjective with kernel $\{(t,\dots,t)\mid n\cdot t=0\}$, hence a covering of degree $n^2$. The preimage of $\OO_{n-1}(\torus-\{0\})$ is $\SO_n(\torus)$, so $\SO_n(\torus)\to\OO_{n-1}(\torus-\{0\})$ is a covering as well. For $m\geq 1$, the map $\OO_m(\torus-\{0\})\to\OO_{m-1}(\torus-\{0\})$ that forgets the last point is a locally trivial fibration whose fiber is the torus with $m$ points removed \cite{FN}; here $\OO_0(\torus-\{0\})$ is a point. The fiber has free fundamental group and the base is aspherical, so $\pi_1(\OO_m(\torus-\{0\}))$ is an extension of $\pi_1(\OO_{m-1}(\torus-\{0\}))$ by a free group. By induction on $m$,  $\cd\pi_1(\SU_n(\torus))=\cd\pi_1(\SO_n(\torus))\leq n-1$. By \eqref{ses special-2}, $\Ac_n$ is an extension of $\pi_1(\SU_n(\torus))$ by $\Z$, so $\cd\Ac_n\leq n$.

For the reverse inequalities, write $[x,y]$ for the image of $(x,y)\in\R^2$ in $\torus$, choose $v_1,\dots,v_{n-1}\in\R$ such that $v_1,\dots,v_{n-1}$ and $-(v_1+\cdots+v_{n-1})$ are pairwise distinct modulo $\Z$, and consider the map
$$
f:(S^1)^{n-1}\to\SO_n(\torus),\qquad (t_1,\dots,t_{n-1})\mapsto \Big([v_1+t_1,v_1],\dots,[v_{n-1}+t_{n-1},v_{n-1}],\Big[-\sum_{k=1}^{n-1}(v_k+t_k),-\sum_{k=1}^{n-1}v_k\Big]\Big).
$$
The projection of $\torus^n_{\spe}$ onto the first $n-1$ factors is an isomorphism onto $\torus^{n-1}$, and its composition with $f$ is the inclusion of the product of the horizontal circles at heights $v_1,\dots,v_{n-1}$. This inclusion is injective on fundamental groups, hence so is $f$, and $\cd\pi_1(\SO_n(\torus))\geq n-1$.

Let $P\to(S^1)^{n-1}$ be the pullback along $f$ of the principal $S^1$-bundle $\SO_n^g(\heis)\to\SO_n(\torus)$. Then $P$ is a closed manifold of dimension $n$, and it is aspherical, being a principal $S^1$-bundle over a torus. Since the bases of both bundles are aspherical, their homotopy long exact sequences reduce to short exact sequences of fundamental groups. The canonical map $P\to\SO_n^g(\heis)$ induces the identity on the fundamental group of the fiber over the base point and the injective morphism $f_*$ on the quotients, so it is injective on fundamental groups. Therefore, $\cd\pi_1(\SO_n^g(\heis))\geq\cd\pi_1(P)\geq n$.
\end{proof}

\begin{corollary}\label{cor: center}
For $n\geq 2$ and $r\geq 1$, the center of $\Ac_n$ is the infinite cyclic groups generated by $q$.
\end{corollary}
\begin{proof}
For $m\geq 0$, let $P_m=\pi_1(\OO_m(\torus-\{0\}))$, so that $P_0$ is trivial. We first show that every subgroup $H$ of finite index in $P_m$, $m\geq 1$, has trivial center. Forgetting the last point gives a short exact sequence $1\to F_m\to P_m\to P_{m-1}\to 1$, where $F_m$, the fundamental group of the torus with $m$ points removed, is the free group of rank $m+1$ \cite{FN}. Therefore, $H$ is an extension of a subgroup of finite index in $P_{m-1}$ by $H\cap F_m$, which has finite index in $F_m$ and is therefore a non-abelian free group. A central element of $H$ maps to a central element of its image in $P_{m-1}$, which is trivial by induction. Thus it lies in $H\cap F_m$ and is central there, so it is trivial.

By the proof of Theorem \ref{cor: cd}, $\SO_n(\torus)\to\OO_{n-1}(\torus-\{0\})$ is a finite covering, so $\pi_1(\SO_n(\torus))$ is a subgroup of finite index in $P_{n-1}$, and it has trivial center. Let $z$ be a central element of $\pi_1(\SU_n(\torus))$. Then $z^{n!}$ lies in $\pi_1(\SO_n(\torus))$ and is central there, so $z^{n!}=1$ and  $z=1$ because $\pi_1(\SU_n(\torus))$ is torsion free. Therefore, $\pi_1(\SU_n(\torus))$ has trivial center. By \eqref{ses special-2}, $\Ac_n$ is a central extension of $\pi_1(\SU_n(\torus))$ by $\<q\>$. The image of the center of $\Ac_n$ is central, hence trivial, so the center of $\Ac_n$ is contained in $\<q\>$, and therefore equal to it.
\end{proof}


\section{Elliptic root systems}\label{sec: ears}

\subsection{} The space $X^{\vdL}$ also appears in the theory of extended affine root systems developed by K.~Saito \cites{Saito-EARS1, Saito-EARS2}. Elliptic Weyl groups and their algebras of invariant theta functions first appeared in Looijenga's work on simple elliptic singularities \cite{Looij-ell}; the axiomatic theory of extended affine root systems was subsequently developed by K.~Saito \cites{Saito-EARS1, Saito-EARS2}. This theory was introduced in order to describe the period domain, the monodromy group, and the ring of monodromy invariant functions for the semi-universal deformation of a simple elliptic hypersurface singularity entirely in terms of root data, in the same way in which a finite root system and the ring of invariants of its Weyl group describe the semi-universal deformation of a simple singularity (see \cite{Saito-EARS1}*{Introduction}). We briefly recall the relevant notions and refer to \cites{Saito-EARS1, Saito-EARS2} for details.

\subsection{}
An \emph{extended affine root system} of rank $\ell$ is a root system $R$, in the generalized sense of \cite{Saito-EARS1}*{(1.2)}, in a real vector space $F$ of dimension $\ell+2$ endowed with a positive semi-definite symmetric bilinear form whose radical has rank $2$ \cite{Saito-EARS1}*{(2.1)}. A \emph{marking} is a one-dimensional subspace $G$ of the radical which is defined over $\mathbb{Q}$; the image of $R$ in $F/G$ is then an affine root system. As in the finite and affine cases, the Weyl group $W_R$ is the group generated by the orthogonal reflections with respect to the elements of $R$. However, $W_R$ does not act properly on any open subset of $F$, and the role played by the Tits cone in \S\ref{sec: ros} is taken over by a complex domain, which we now describe.

\subsection{}
Let $(R,G)$ be a marked extended affine root system, let $a$ be a generator of $G\cap Q(R)$, and let $b$ be such that the intersection of $Q(R)$ with the radical is $\Z a\oplus\Z b$. The \emph{hyperbolic extension} of $F$ is a real vector space $\tilde F\supset F$ of dimension $\ell+3$, endowed with a symmetric bilinear form which extends the one on $F$ and whose radical is $\R a$; it is unique up to isomorphism \cite{Saito-EARS2}*{(2.6)}. The orthogonal reflections of $\tilde F$ with respect to the elements of $R$ generate a group $\widetilde W_R$, the \emph{extended Weyl group}; it is a central extension of $W_R$ by an infinite cyclic group \cite{Saito-EARS2}*{(2.6.1), (2.7)}. The group $\widetilde W_R$ acts properly discontinuously, through the dual action, on the complex domain
\begin{equation}\label{eq: saito-domain}
\tilde{\mathbb E}=\{x\in\mathrm{Hom}_\R(\tilde F,\C)~|~ x(a)=1,\ \mathrm{Im}\,x(b)>0\}
\end{equation}
of complex dimension $\ell+2$ \cite{Saito-EARS2}*{(3.1.1), (3.5)}. The function $\tau(x)=x(b)$ realizes $\tilde{\mathbb E}$ as a family of complex affine spaces over the upper half-plane. The $\widetilde W_R$-invariant theta functions on $\tilde{\mathbb E}$ form an algebra $S^W$, which is a polynomial algebra over the ring of holomorphic functions in $\tau$ \cite{Saito-EARS2}*{(4.3), (4.5)}. The space $\operatorname{Spec}(S^W)$ contains $\widetilde W_R\backslash\tilde{\mathbb E}$ as the complement of the image of a zero section \cite{Saito-EARS2}*{(3.6), (4.7)}. Let $\Theta_A$ be the Jacobian of $\tau$ and a homogeneous system of generators of $S^W$. On $\widetilde W_R\backslash\tilde{\mathbb E}$ the discriminant $\Theta_A^2=0$ is the image of the union of the hyperplanes $\{x~|~x(\alpha)=0\}$, $\alpha\in R$, and, $\Theta_A$ being homogeneous of positive degree, the discriminant also contains the image of the zero section \cite{Saito-EARS2}*{(4.5), (4.7)}. Hence the complement of the discriminant in $\operatorname{Spec}(S^W)$ is the space of regular orbits of $\widetilde W_R$ on $\tilde{\mathbb E}$. Following \cite{Saito-OWR}, we call it the \emph{elliptic discriminant complement}. When $(R,G)$ arises from a simple elliptic hypersurface singularity, $\operatorname{Spec}(S^W)$ is identified with the base of its semi-universal deformation \cite{Saito-EARS2}*{\S1 and Appendix}, so that the elliptic discriminant complement is the complement of the discriminant in the sense of \S\ref{sec: ros}. This space should be distinguished from the regular orbit space of the elliptic Weyl group acting on $E_\tau\otimes Q^\vee$ for a fixed elliptic curve $E_\tau$, whose quotient was described by Looijenga \cite{Looij-ell}, and which in type A is the space of special configurations of $n$ points on $E_\tau$. K.~Saito has asked whether the elliptic discriminant complements are $K(\pi,1)$, and has suggested that this may fail in general \cites{Saito-OWR, Saito-NC}; see also Remark \ref{rem: NC}.

\subsection{}
We now specialize to type $A$. Let $F=V\oplus\R a\oplus\R b$, and extend $(\cdot,\cdot)$ to $F$ by declaring $a$ and $b$ to be orthogonal to $F$. Let
\begin{equation}
R^{\rm ell}=\{\alpha+ma+hb~|~\alpha\in R,\ m,h\in\Z\},\qquad G=\R a.
\end{equation}
One checks directly that $(R^{\rm ell},G)$ is a marked extended affine root system; all its exponents are equal to $1$, and it is the marked extended affine root system of type $A^{(1,1)}_{n-1}$ in the notation of \cite{Saito-EARS2}*{(2.4), Table 1}. Its image in $F/G$ is identified with $R^{\aff,{\rm re}}$ via $\alpha+hb\mapsto\alpha+h\delta$. The hyperbolic extension is $\tilde F=F\oplus\R\tilde\lambda$, where $(\tilde\lambda,b)=1$ and $(\tilde\lambda, V\oplus\R a\oplus\R\tilde\lambda)=0$. We identify the subspace $V\oplus\R b\oplus\R\tilde\lambda$ of $\tilde F$ with $V^{\aff}$ via $b\mapsto\delta$, $\tilde\lambda\mapsto\Lambda_0$; this identification is compatible with the bilinear forms. The following result shows that, under this identification, the extended Weyl group of $(R^{\rm ell},G)$ is $\Wdaff$ (and therefore $W_{R^{\rm ell}}=\Wdaff/\langle\tau_\delta\rangle$), and that Saito's domain \eqref{eq: saito-domain} is van der Lek's domain $\Omega^{\vdL}$.
\begin{proposition}\label{prop: saito}
The elliptic discriminant complement of type $A^{(1,1)}_{n-1}$ is biholomorphic to $X^{\vdL}$.
\end{proposition}
\begin{proof}
For $x\in\tilde{\mathbb E}$, let $z_x\in V^{\aff}\otimes_\R\C$ be defined by $(z_x,u)=x(u)$ for all $u\in V^{\aff}$. The bilinear form on $\tilde F$ is non-degenerate on $V^{\aff}$, which is a complement of the radical $\R a$. Therefore, the map $\{x\in\mathrm{Hom}_\R(\tilde F,\C)~|~x(a)=1\}\to V^{\aff}\otimes_\R\C$,  $x\mapsto z_x$ is a complex affine bijection. This map restricts and co-restricts to a biholomorphism $\tilde{\mathbb E}\to \Omega^{\vdL}$. Indeed,  $x(b)=(z_x,\delta)$ is the $\Lambda_0$-coordinate of $z_x$, and the condition $\mathrm{Im}\,x(b)>0$ is equivalent to  $\mathrm{Im}\,z_x\in\mathring{I}$. 

Let $\tilde\alpha=\beta+ma\in R^{\rm ell}$, where $\beta=\alpha+hb$, and let $\tilde w_{\tilde\alpha}$ be the corresponding reflection of $\tilde F$. Since $(\tilde\alpha,\tilde\alpha)=2$ and $a$ lies in the radical, we have $\tilde w_{\tilde\alpha}(u)=u-(u,\beta)\tilde\alpha$. As $x(\tilde\alpha)=x(\beta)+m$, we obtain
\begin{equation}
z_{x\circ\tilde w_{\tilde\alpha}}=z_x-\bigl((z_x,\beta)+m\bigr)\beta,
\end{equation}
that is, $\tilde w_{\tilde\alpha}$ acts on $\Omega^{\vdL}$ as the reflection with respect to $H_{\beta,-m}+\iu H_{\beta,0}$, where $\beta$ is identified with $\alpha+h\delta$. (The dual action $x\mapsto x\circ g$ is a right action; we let $g$ act by $x\mapsto x\circ g^{-1}$, which does not change the image of the group.) The reflections with $m=0$ generate $\Waff$, and the composition of the reflections with respect to $H_{\beta,-m}+\iu H_{\beta,0}$ and $H_{\beta,0}+\iu H_{\beta,0}$ is $\tau_{-m\beta}$. Hence the image of the extended Weyl group is $\Waff\ltimes\{\tau_\beta\}_{\beta\in Q^{\aff}}=\Wdaff$. The action is faithful, since $\tilde{\mathbb E}$ spans $\mathrm{Hom}_\R(\tilde F,\C)$. Therefore, the map $x\mapsto z_x$  intertwines the action of the extended Weyl group of $(R^{\rm ell},G)$ with the action of $\Wdaff$, and, since  $x(\tilde\alpha)=(z_x,\beta)+m$, it maps the hyperplane $\{x~|~x(\alpha+ma+hb)=0\}$ onto $H_{\alpha+h\delta,-m}+\iu H_{\alpha+h\delta,0}$. 
Our claim now follows from \cite{Saito-EARS2}*{(4.5) Theorem 3, (4.7)}, as explained above.
\end{proof}
\begin{corollary}\label{cor: saito}
The regular orbit space of $\widetilde W_{A^{(1,1)}_{n-1}}$ on $\tilde{\mathbb E}$  is $K(\pi,1)$, and its fundamental group is $\Ac_n$.
\end{corollary}
\begin{proof}
This follows from Proposition \ref{prop: saito}, Theorem \ref{thm: X-kpi1}, and Theorem \ref{thm: daag}.
\end{proof}

\begin{corollary}\label{cor: degree5}
Let $C_E\subset\C^5$ be the cone over an elliptic normal curve $E$ of degree $5$ in $\mathbb P^4$, and let $S^-\cong\C^5$ be the negative-weight part of the base of its semi-universal deformation \cite{Pin74}*{\S9}. The complement of the discriminant in $S^-$ is $K(\pi,1)$;  its fundamental group is a central extension of $\pi_1(\SU_5(E))\cong\Ac_5/\<q\>$ by $\Z$.
\end{corollary}
\begin{proof}
By \cite{Mer82}*{Thm.~6.1, Thm.~7.3, Cor.~7.5}, the complement of the discriminant is the quotient by $\mathfrak{S}_5$ of the complement of the root hypertori in a $\C^*$-bundle over $H=Q(A_4)\otimes E=\{(e_1,\dots,e_5)\in E^5\mid \sum e_a=0\}$; the group $\mathfrak{S}_5$ acts linearly on the fibers, and freely on this complement. The hypertori are $\{e_a=e_b\}$, so the complement of the discriminant is a principal $\C^*$-bundle over $\SU_5(E)$. The base is aspherical by Remark \ref{rem: sc-torus}, so the homotopy exact sequence shows that the total space is aspherical and that its fundamental group is an extension of $\pi_1(\SU_5(E))$ by $\pi_1(\C^*)=\Z$. The extension is central because the structure group $\C^*$ is connected, and $\pi_1(\SU_5(E))\cong\Ac_5/\<q\>$ by Corollary \ref{cor: fund-gr}.
\end{proof}

\subsection{} An \emph{NC-twin} is a concept K. Saito introduced to look for second homotopy classes in a space $X$ whose fundamental group $\pi_1(X)$ has a positive presentation, using the failure of cancellation in the associated monoid.  Let $M^+$ be the monoid defined by the same positive relations as the group, with $\sim$ denoting equality in the monoid. A quadruple $(\mathbf{a},\mathbf{b},\mathbf{c},\mathbf{d})$ of monoid elements is a \emph{non-cancellative tuple} (NC-tuple) over the kernel $(\mathbf{b},\mathbf{c})$ if $\mathbf{abd}\sim \mathbf{acd}$ but $\mathbf{b}\not\sim \mathbf{c}$. An NC-tuple is said to be reduced if $\mathbf{a}$ and $\mathbf{d}$ are minimal with respect to left and, respectively, right divisibility;  it is said to have minimal kernel if $\mathbf{b}$ and $\mathbf{c}$ share no common left or right divisor. A pair of reduced, minimal NC-tuples over the same kernel is called an NC-twin.

\begin{remark}\label{rem: NC}
K.~Saito \cite{Saito-NC} associates to each NC-twin of the monoid $M^+$ second homotopy classes ($\Pi$-classes) and has suggested that, for elliptic discriminant complements, these classes are non-vanishing and thus they may be used to detect higher homotopy of elliptic regular orbit spaces \cites{Saito-OWR, Saito-NC}.
For the marked elliptic root system of type $A^{(1,1)}_2$, the elliptic Artin group of \cites{Yam00, SS09} is generated by $a_i, a_i^*$, $i\in\Z/3\Z$, subject to the following relations, where $x_i=a_ia_i^*$:
$$uvu=vuv\ \ (u\in\{a_i,a_i^*\},\ v\in\{a_j,a_j^*\},\ i\neq j),\qquad a_jx_ia_jx_i=x_ia_jx_ia_j,\qquad x_jx_i=a_jx_ia_j\ \ (i\neq j).$$
The assignment $a_i\mapsto T_i$, $a_i^*\mapsto T_i^{-1}X_{\alpha_i}$ identifies this group with $\Ac_3$. In the associated monoid, $x_0x_1\neq x_1x_0$, but
$$x_0x_1a_0^*=x_1x_0a_0^*\quad\text{and}\quad x_0x_1a_1^*=x_1x_0a_1^*,$$
and one checks that $(1,x_0x_1,x_1x_0,a_0^*)$ and $(1,x_0x_1,x_1x_0,a_1^*)$ form an NC-twin over a minimal kernel. By Proposition \ref{prop: saito} and Theorem \ref{thm: X-kpi1}, the elliptic discriminant complement of type $A^{(1,1)}_2$ is aspherical, so all of its $\Pi$-classes vanish. The same phenomenon occurs for the elliptic presentation of type $A^{(1,1)}_{n-1}$, $n\geq 4$, and for
van der Lek's positive presentation of $\Ac_n$, $n\geq 3$.
\end{remark}



\section{The space of special configurations of two points}\label{sec: two points}

\subsection{} The $S^1$-principal bundle $\SU_2^g(\heis_r)\to \SU_2(\torus)$ can be described in more classical terms. A special configuration of two points on $\torus$ is of the form $\{t,-t\}$, so $\SU_2(\torus)$ is the space of regular orbits of the inverse map of $\torus$. This involution has exactly four fixed points, the points of $\torus[2]$, and its space of orbits is homeomorphic to the sphere $S^2$. Indeed, if we realize $\torus$ as the square $[0,1]^2$ with sides identified as usual, the space of orbits is the rectangle $[0,1/2]\times[0,1]$ with sides identified as in Figure \ref{fig:fundamental domain}, and the points with non-trivial stabilizer are $(0,0)$, $(1/2,0)$, $(0,1/2)$, $(1/2,1/2)$. Hence $\SU_2(\torus)$ is homeomorphic to $S^2$ minus four points, and $\SU_2^g(\heis_r)$ is an $S^1$-principal bundle over $S^2$ minus four points and therefore a trivial fibration since an oriented circle fibration over a non-compact surface base is trivial.
\begin{figure}[ht]
    \centering
    \begin{tikzpicture}[scale=.40]
        \draw[->](0,0)--(1.5,0);
        \draw(1.5,0)--(3,0);
        
        \draw[->>](0,0)--(0,1.5);

        \draw[->>] (0,6)--(0,4.5);
        \draw(0,1.5)--(0,4.5);
        
        \draw[->>>](3,0)--(3,1.5);

        \draw[->>>] (3,6)--(3,4.5);
        \draw(3,1.5)--(3,4.5);
        
        \draw[->](0,6)--(1.5,6);
        \draw(1.5,6)--(3,6);

        \draw[dashed](0,3)--(3,3);
    \end{tikzpicture}
    \figcaption{\text{ }$S^2$}
    \label{fig:fundamental domain}
\end{figure}
We show that $\SU_2^g(\heis_r)$ can be identified with the complement of four fibers of the Seifert fibration $M(0;(1,r))$, that is, of the lens space $L(r,1)$. We refer to \cite{JN} for the theory of Seifert fibrations.

\subsection{} Let $\Sheis^{2,g}_{r,\Z}=\heis^{2,g}_{r,\Z}\cap\Sheis^{2,g}_{\R}$, where $\heis^{2,g}_{r,\Z}$ is the image of $\heisrz\times\heisrz$ in $\heisr^{2,g}$. In this section we identify $\Sheis^{2,g}_{\R}$ with $\R^3$ via $\<x,y;-x,-y;z\>\mapsto(x,y,z)$. The group law becomes
\begin{equation}\label{eq: SH2-law}
(x,y,z)\cdot(x',y',z')=\bigl(x+x',\,y+y',\,z+z'+2(xy'-x'y)\bigr),
\end{equation}
and the description of $\heisrz$ in \S\ref{sec: r-heis} gives
\begin{equation}\label{eq: SH2-lattice}
\Sheis^{2,g}_{r,\Z}=\left\{(p,q,w)~\Big|~p,q\in\Z,\ w\in\tfrac{2}{r}\Z\right\}.
\end{equation}
This group is generated by $a'=(1,0,0)$, $b'=(0,1,0)$, and the central element $c'=(0,0,\tfrac2r)$; by \eqref{eq: SH2-law}, $[a',b']=(0,0,4)=c'^{\,2r}$. Let
$$\Sheis^{2,g}_r=\Sheis^{2,g}_{\R}/\Sheis^{2,g}_{r,\Z}$$
be the space of orbits for the right action by multiplication. The map $(x,y,z)\mapsto (x,y)$ induces an $S^1$-principal bundle $\Sheis^{2,g}_r\to\torus$, for the $S^1$-action $\gamma\cdot(x,y,z)=(x,y,z+\tfrac{2\gamma}{r})$. Since $[a',b']=c'^{\,2r}$, its Euler number is $\pm 2r$ (see, e.g., \cite{scott}).

The arguments of \S\ref{sec: SH} apply verbatim with $\heisrz$ in place of $\heisz$. They identify $\SO_2^g(\heis_r)$ with the complement in $\Sheis^{2,g}_r$ of the four fibers over $\torus[2]$. Under this identification, the action of the transposition in $\mathfrak{S}_2$ is induced by the automorphism
$$\iota(x,y,z)=(-x,-y,z)$$
of $\Sheis^{2,g}_{\R}$, which permutes the two factors $\heisr$. Thus $\SU_2^g(\heis_r)=\<\iota\>\backslash\SO_2^g(\heis_r)$.

\begin{lemma}\label{lem: iota}
The automorphism $\iota$ induces an orientation-preserving involution of $\Sheis^{2,g}_r$ that commutes with the $S^1$-action. Its fixed point set is the union of the four fibers of $\Sheis^{2,g}_r\to\torus$ over $\torus[2]$, and these fibers are fixed pointwise.
\end{lemma}
\begin{proof}
The group law \eqref{eq: SH2-law} and the lattice \eqref{eq: SH2-lattice} are invariant under $(x,y)\mapsto(-x,-y)$, so $\iota$ descends to $ \Sheis^{2,g}_r$. It commutes with the $S^1$-action, since it does not change the last coordinate. It covers the inverse map of $\torus$, hence its fixed points lie over $\torus[2]$. If $(x,y)\in\{0,\tfrac12\}^2$, then by \eqref{eq: SH2-law}
$$(x,y,z)^{-1}\cdot\iota(x,y,z)=(-2x,-2y,0)\in\Sheis^{2,g}_{r,\Z},$$
so $\iota$ fixes the fiber over $(x,y)$ pointwise. Finally, $\iota$ acts as $-1$ on the base and trivially on the fibers, so it preserves the orientation.
\end{proof}

\subsection{} Let $M_r=\<\iota\>\backslash \Sheis^{2,g}_r$.
\begin{proposition}\label{prop: lens space}
The space $M_r$ is a closed Seifert $3$-manifold homeomorphic (as a Seifert manifold) to the lens space $L(r,1)=M(0;(1,r))$.
\end{proposition}
\begin{proof}
By Lemma \ref{lem: iota}, $\iota$ is a smooth orientation-preserving involution whose fixed point set is a disjoint union of four circles. By the linearization of smooth finite group actions at fixed points, $\iota$ acts near each fixed point as a rotation by $\pi$ in the normal plane. Since the quotient of $\R^2$ by a rotation by $\pi$ is homeomorphic to $\R^2$, the space $M_r$ is a closed $3$-manifold.

Let $\gamma\in S^1$ and $m\in \Sheis^{2,g}_r$ with $\gamma\cdot m\in\{m,\iota(m)\}$. If $\gamma\cdot m=\iota(m)$, then $m$ and $\iota(m)$ lie in the same fiber, so $m$ lies over $\torus[2]$ and $\iota(m)=m$. In either case $\gamma\cdot m=m$, hence $\gamma=1$. Therefore, the induced $S^1$-action on $M_r$ is free, and $M_r\to S^1\backslash M_r=\<\pm1\>\backslash\torus\cong S^2$ is an $S^1$-principal bundle.

The quotient map $\Sheis^{2,g}_r\to M_r$ is $S^1$-equivariant, covers the degree $2$ map $f:\torus\to S^2$, and restricts to bijections between fibers. Therefore, $\Sheis^{2,g}_r\cong f^*M_r$ as $S^1$-principal bundles. Comparing Euler numbers gives $\pm2r=2\,e(M_r)$, that is, $e(M_r)=\pm r$. An $S^1$-principal bundle over $S^2$ with Euler number $\pm r$ is  (as a Seifert fibration) the lens space $L(r,1)=M(0;(1,r))$, up to orientation  \cite{JN}.
\end{proof}

\subsection{}
We can now give the following description of $\SU_2^g(\heis_r)$.
\begin{proposition}\label{prop: SU2}
$\SU_2^g(\heis_r)$ is a(trivial) Seifert fibration, homeomorphic to the complement in $M(0;\!(1,r))$ of the four fibers over the images of the points of $\torus[2]$.
\end{proposition}
\begin{proof}
We have $\SU_2^g(\heis_r)=\<\iota\>\backslash\SO_2^g(\heis_r)$, and $\SO_2^g(\heis_r)$ is the complement in $\Sheis^{2,g}_r$ of the four fibers over $\torus[2]$. These fibers are $\iota$-stable by Lemma \ref{lem: iota}. Hence $\SU_2^g(\heis_r)$ is the complement in $M_r$ of their images, which are four fibers of $M_r\to S^2$, and the identification is $S^1$-equivariant. The claim now follows from Proposition \ref{prop: lens space}. 
\end{proof}
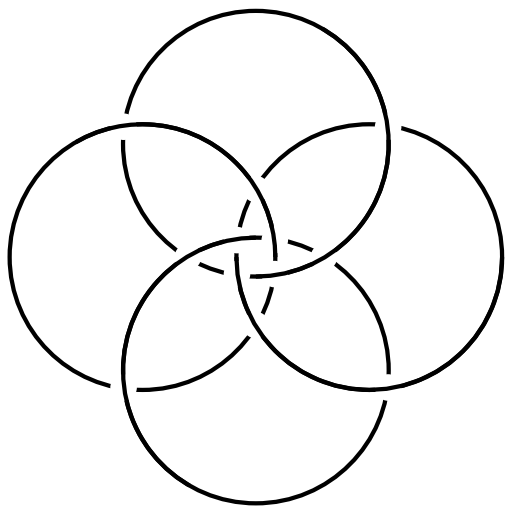
\begin{figure}[ht]
    \centering
    \begin{tikzpicture}[every node/.style={scale=.7}, scale=0.5]
    \draw[thick] (0,1.5) circle (50 pt);
    \draw[thick] (0,-1.5) circle (50 pt);
    
    \draw[thick] (1.5,0) circle (50pt);
    
    \draw[thick] (-1.5,0) circle (50 pt);

        \fill[color=white] (.9,0) circle (5 pt); 
    \fill[color=white] (-.9,0) circle (5 pt); 

    \fill[color=white] (0,.9) circle (5 pt); 
    \fill[color=white] (0,-.9) circle (5 pt); 

    \fill[color=white] (.25,.225) circle (5pt); 
    \fill[color=white] (.25,-.225) circle (5pt); 
    \fill[color=white] (-.25,.225) circle (5pt); 
    \fill[color=white] (-.25,-.225) circle (5pt); 

    \fill[color=white] (1.75, 1.725) circle (5pt); 
    \fill[color=white] (1.75, -1.725) circle (5pt); 
    \fill[color=white] (-1.75, 1.725) circle (5pt); 
    \fill[color=white] (-1.75, -1.725) circle (5pt); 

   \draw [thick,domain=0:120] plot ({1.7575*cos(\x)-1.5}, {1.7575*sin(\x)});
   \draw [thick, domain=90:240] plot ({1.7575*cos(\x)}, {1.7575*sin(\x)-1.5});
    \draw [thick,domain=180:360] plot ({1.7575*cos(\x)+1.5}, {1.7575*sin(\x)});
   \draw [thick,domain=90:240] plot ({-1.7575*cos(\x)}, {-1.7575*sin(\x)+1.5});

\end{tikzpicture}
    \figcaption{The 4-component right-handed Hopf link}
    \label{fig: Hopf-link-bw}
\end{figure}
\begin{remark}\label{rem: 4-link} For $r=1$, Proposition \ref{prop: lens space} identifies $M_1\to S^2$ with the Hopf fibration $S^3\to S^2$, up to orientation. In this case, $\SU_2^g(\heis)$ is the complement of a $4$-component link in $S^3$ whose components are fibers of the Hopf fibration. Links whose components are fibers in some Hopf fibration are called Hopf links; they are the simplest examples of great circle (or geodesic) links in $S^3$. Great circle links with up to five components are classified in \cite{Walsh}*{Chapter 2}. According to this classification, there are exactly three great circle links with four components. Among them there is a unique $4$-component Hopf link whose components are fibers of the standard Hopf fibration, called in \cite{Walsh} the right-handed, or positive, Hopf link; this link, up to mirror image, is the one shown in Figure \ref{fig: Hopf-link-bw}. The link is denoted by $R_1^{4*}$ in \cite{CP}, where its HOMFLY polynomial is also computed, and it is one of the six four-component rotationally symmetric rose links. For $r\geq 2$, Proposition \ref{prop: SU2} exhibits the corresponding link in $L(r,1)$ as four regular fibers of the Seifert fibration $L(r,1)\to S^2$; we do not pursue a description of this link by a diagram.
\end{remark}

\section{The double affine arrangement of type C}\label{sec: type C}

\subsection{} In this section we sketch how the arguments of \S\ref{sec: ros}, \S\ref{sec: heis}, and \cite{IR-heis} extend to the extended Coxeter group of type $C^{(1)}_n$.  We only indicate where the arguments need to be modified.

Since the roots of $C^{(1)}_n$ have two lengths the root and co-root lattices are different. We follow the following \emph{co-root convention}: the reflection hyperplanes are defined by the roots, as in \eqref{eq: H-beta-k}, \eqref{eq: Y-vdL}, and the translations \eqref{eq: tau_beta}, \eqref{eq: lambda_mu} are by the coroot lattice. Equivalently, the extended Coxeter group acts on the contragredient of the reflection representation, which we identify with $V^{\aff}$ by means of the invariant form.

Fix $n\geq 1$. Let $V=\R^n$ with the Euclidean scalar product and the standard basis $\eps_1,\dots,\eps_n$, and define $V^{\aff}=V\oplus\R\delta\oplus\R\Lambda_0$ and its bilinear form as in \S\ref{sec: ros}. Let
$$
R^{\aff,{\rm re}}_C=\{\pm2\eps_k+h\delta~|~1\leq k\leq n,\ h\in\Z\}\cup\{\pm\eps_j\pm\eps_k+h\delta~|~1\leq j<k\leq n,\ h\in\Z\}
$$
be the set of real roots of the affine root system of type $C^{(1)}_n$, and let $W^{\aff}_C$ be the group generated by the orthogonal reflections $\sigma_\beta$, $\beta\in R^{\aff,{\rm re}}_C$. Its finite part is the hyperoctahedral group $W_n=\mathfrak S_n\ltimes\{\pm1\}^n$, and $W^{\aff}_C=W_n\ltimes\{\lambda_\mu\}_{\mu\in\Z^n}$, with $\lambda_\mu$ given by the formula \eqref{eq: lambda_mu-formula}.

For $\beta\in R^{\aff,{\rm re}}_C$ let $\beta^\vee=2\beta/(\beta,\beta)$, and let $Q^{\aff,\vee}_C=\Z^n\oplus\Z\tfrac{\delta}{2}$ be the coroot lattice. We denote by $W^{\rm daff}_C$ the semidirect product of $W^{\aff}_C\ltimes \{\tau_\mu\}_{\mu\in Q^{\aff,\vee}_C}$, the double affine Weyl group of type $C^{(1)}_n$. The reflection with respect to $H_{\beta,k}+\iu H_{\beta,0}$ is $\tau_{k\beta^\vee}\sigma_\beta$. Accordingly, we define $Y^{\vdL}_C$ by \eqref{eq: Y-vdL}, with $R$ of type $C_n$, and we let $X^{\vdL}_C=W^{\rm daff}_C\backslash Y^{\vdL}_C$.

\subsection{} The automorphism $\iota\<x,y;z\>=\<-x,-y;z\>$ of $\heisr$ preserves $\heisrz$, so it induces an involution of $\heis_r$, also denoted by $\iota$, which commutes with the $S^1$-action and covers the inverse map of $\torus$. As in \cite{IR-heis}*{\S4}, let $\OO_n(\heis_r)=\heis_r^n-\Delta_{\heis_r^n}$, and let $\OO_n^g(\heis_r)$ be its image in $\heis_r^{n,g}$.
\begin{definition}
Let $\OO^C_n(\heis_r)\subset\OO_n(\heis_r)$ be the open subset of configurations $(p_1,\dots,p_n)$ such that $\pi(p_k)\notin\torus[2]$,  $1\leq k\leq n$, and $\pi(p_j)\neq-\pi(p_k)$, $1\leq j\neq k\leq n$. Let $\OO^{C,g}_n(\heis_r)$ denote the image of $\OO^C_n(\heis_r)$ in $\OO_n^g(\heis_r)$. The group $W_n$ acts on both spaces, $\mathfrak S_n$ by permuting the points and the $k$-th sign change by applying $\iota$ to the $k$-th point. We denote
$$
\U^C_n(\heis_r)=W_n\backslash\OO^C_n(\heis_r)\quad\text{and}\quad \U^{C,g}_n(\heis_r)=W_n\backslash\OO^{C,g}_n(\heis_r).
$$
\end{definition}
The action of $W_n$ is free, since it is free on the image of $\OO^C_n(\heis_r)$ in $\torus^n$.

\begin{proposition}\label{prop: vdL-C}
The spaces $X^{\vdL}_C$ and $\U^{C,g}_n(\heis_2)$ have the same homotopy type.
\end{proposition}
\begin{proof}
The proofs of Proposition \ref{prop: vdL-(1,1)} (following \cite{Ion}*{\S3.1} ) and Proposition \ref{prop: SU-(1,1)} apply with the following modifications. The group $W^{\rm daff}_C$ acts on $\Omega=(V+\iu V)\times\R$ by the formulas \eqref{eq: actions}, now with $\sigma\in W_n$ and $\beta,\mu\in\Z^n$, together with
$$
\tau_{\delta/2}(v_1+\iu v_2;u)=(v_1+\iu v_2;u+\tfrac12).
$$
The deformation retraction $F$ is unchanged, since it only uses that $W^{\aff}_C$ fixes $\delta$ and that $Q^{\aff,\vee}_C$ is orthogonal to $\delta$, and the map $\phi$ is equivariant by the same computation. The hyperplanes behave exactly as in type $A$. Therefore, $X^{\vdL}_C$ has the homotopy type of $\X_C=W^{\rm daff}_C\backslash\Y_C$, where $\Y_C$ is defined by \eqref{eq: Y} with $R$ of type $C_n$. Explicitly, $v_1+\iu v_2$ lies on one of these hyperplanes if and only if $(2v_{1,k},2v_{2,k})\in\Z^2$ for some $k$, or $(v_{1,j}\pm v_{1,k},\,v_{2,j}\pm v_{2,k})\in\Z^2$ for some $j\neq k$.

By \eqref{eq: Hn-commutator}, $[\tau_\beta,\lambda_\mu]=\tau_\delta^{(\beta,\mu)}=\tau_{\delta/2}^{2(\beta,\mu)}$. Therefore, $\tau_{\delta/2}$ is a central square root of the commutators, and $\heis_2$ (defined in \S\ref{sec: r-heis}) plays the role of $\heis$. More precisely, the map 
$F'(x+\iu y;s)=\<x_1,y_1;\dots;x_n,y_n;2s\>$
in the proof of Proposition \ref{prop: SU-(1,1)}, now with values in $\heisr^{n,g}$, satisfies $F'(h\cdot p)=f(h)F'(p)$, where $f(\tau_\beta)=\<\beta,0;0\>$, $f(\lambda_\mu)=\<0,\mu;0\>$, $f(\tau_{\delta/2})=\<0,0;1\>$, and $f$ is an isomorphism from the subgroup generated by these elements onto the image $\heis^{n,g}_{2,\Z}=\{\<x,y;z\>~|~x,y\in\Z^n,\ z\in\Z\}$ of $\heis_{2,\Z}^n$ in $\heisr^{n,g}$. The group $W_n$ acts on $\heisr^{n,g}$ by permuting the factors and by applying $\iota$ to individual factors, and $F'$ is $W_n$-equivariant. The hyperplanes for the roots $\pm2\eps_k$ and $\pm\eps_j\pm\eps_k$ correspond to the configurations that have a point over $\torus[2]$, and two points over $\pm t$ for some $t\in\torus$, respectively. As in the proof of Proposition \ref{prop: SU-(1,1)}, we obtain a homeomorphism between $\X_C$ and $\U^{C,g}_n(\heis_2)$.
\end{proof}

\subsection{} For $n=1$ we have  $W_1=\<\iota\>$. As explained in \S\ref{sec: two points}, the space $\Sigma=\<\pm1\>\backslash(\torus-\torus[2])$ is homeomorphic to the sphere with four points removed. As in the proof of Proposition \ref{prop: lens space}, the $S^1$-action on
$$
N_r=\U^C_1(\heis_r)=\<\iota\>\backslash\left(\heis_r-\pi^{-1}(\torus[2])\right)
$$
is free, and $N_r\to\Sigma$ is an $S^1$-principal bundle. The isomorphism $\Sheis^{2,g}_\R\to\heisr$, $(x,y,z)\mapsto\<x,y;\tfrac z2\>$, maps $\Sheis^{2,g}_{r,\Z}$ onto $\heis_{2r,\Z}$ and is compatible with $\iota$ and with the $S^1$-actions. Therefore, by Proposition \ref{prop: SU2}, $N_{2r}$ and $\SU_2^g(\heis_r)$ are homeomorphic as $S^1$-principal bundles. In particular, for $n=1$ the space $X^{\vdL}_C$ has the homotopy type of the complement of the $4$-component Hopf link of Remark \ref{rem: 4-link}, as it should, since $C_1=A_1$.

\subsection{}
For arbitrary $n$, the quotient of $\OO^C_n(\heis_r)$ by $\{\pm1\}^n$ is the space $\OO_n(N_r)$ of ordered configurations of $n$ points lying in distinct fibers of $N_r\to\Sigma$, and the quotient of $\OO^{C,g}_n(\heis_r)$ is its quotient $\OO^g_n(N_r)$ by gauge equivalence. Therefore, $\U^C_n(\heis_r)$ and $\U^{C,g}_n(\heis_r)$ are the configuration spaces $\U_n(N_r)$ and $\U^g_n(N_r)$ of \cite{IR-heis}, with the $S^1$-principal bundle $N_r\to\Sigma$ in place of $\heis_r\to\torus$.

\begin{theorem}\label{thm: X-kpi1-C}
For $n,r\geq1$, the spaces $\U^C_n(\heis_r)$ and $\U^{C,g}_n(\heis_r)$ are $K(\pi,1)$. In particular, $X^{\vdL}_C$ is $K(\pi,1)$.
\end{theorem}
\begin{proof}
The arguments of \cite{IR-heis}*{\S4} apply verbatim with $N_r\to\Sigma$ in place of $\heis_r\to\torus$. The group $W_n\ltimes(S^1)^n$ acts freely on $\OO^C_n(\heis_r)$ with quotient $\U_n(\Sigma)$, and, since the sign changes commute with the $S^1$-action, $W_n\times S^1$ acts freely on $\OO^{C,g}_n(\heis_r)$ with the same quotient. By \cite{IR-heis}*{Proposition 3.4}, the canonical maps $\U^C_n(\heis_r)\to\U_n(\Sigma)$ and $\U^{C,g}_n(\heis_r)\to\U_n(\Sigma)$ are an $(S^1)^n$-fibration and an $S^1$-principal bundle. The space $\U_n(\Sigma)$ is $K(\pi,1)$ by \cite{FN}; the proof of \cite{IR-heis}*{Theorem 3.10} applies verbatim to $F=S^2$ and $Q\neq\emptyset$. The first claim follows from \cite{IR-heis}*{Corollary 3.3(i)}, and the second from Proposition \ref{prop: vdL-C}.
\end{proof}

\subsection{}
Since $\Sigma$ is not compact, the oriented circle bundle $N_r\to\Sigma$ is trivial. A section defines a fiber coordinate on $N_r$, and on $\U^{C,g}_n(\heis_r)=\mathfrak S_n\backslash\OO^g_n(N_r)$ the sum of the fiber coordinates of the points of a configuration is well defined. This gives a homeomorphism $\U^{C,g}_n(\heis_r)\cong\U_n(\Sigma)\times S^1$ and, by Proposition \ref{prop: vdL-C}, the following.

\begin{proposition}\label{prop: AC}\label{rem: type C}
 The double affine Artin group $\Ac^C_n$  is torsion free of cohomological dimension $$\cd\Ac^C_n=n+1.$$
 Its center is generated by the fiber class and it splits as a direct factor $\Ac^C_n\cong\pi_1(\U_n(\Sigma))\times\Z$.
\end{proposition}
\begin{proof}
The  splitting $\Ac^C_n\cong\pi_1(\U_n(\Sigma))\times\Z$, with $\Z$ generated by the fiber class, is a consequence of  $\U^{C,g}_n(\heis_r)\cong\U_n(\Sigma)\times S^1$.
The group $\pi_1(\U_n(\Sigma))$ is torsion free and the fibrations of \cite{FN} have fibers with free fundamental groups of rank at least $3$, so the argument of Corollary \ref{cor: center}, with $\Sigma$ in place of $\torus-\{0\}$, shows by induction on $n$ that $\pi_1(\U_n(\Sigma))$ has trivial center. The space $X^{\vdL}_C$ is a finite-dimensional $K(\pi,1)$ by Theorem \ref{thm: X-kpi1-C}, and the argument of Theorem \ref{cor: cd}, with the horizontal circles replaced by $n$ concentric circles around one of the punctures of $\Sigma$, gives $\cd\Ac^C_n=n+1$.
\end{proof}
This is in contrast with type $A$ where by Theorem \ref{thm: daag}, for $n\geq3$ every morphism $\Ac_n\to\Z$ must send $q$ into $2n\Z$, so \eqref{ses special-2} does not split. In type $C$ the splitting is already visible in van der Lek's presentation \cite{lek-thesis} (or \cite{IS}*{Propositions 3.13 and 4.2}).

\subsection{}
The space $\U_n(\Sigma)$ is the space of regular orbits of the elliptic Weyl group of type $C^{(1,1)}_n$ \cite{DM}*{Lemma 1.8}. Therefore, Proposition \ref{prop: AC} gives a conceptual proof of the type $C$ case of \cite{DM}*{Conjecture 3.7}, which is verified in \cite{DM}*{Remark 3.8} using the presentation in \cite{IS}.

\begin{proposition}\label{prop: saito-C}
For $n\geq 2$, the elliptic discriminant complement of type $C^{(1,1)}_n$ is biholomorphic to $X^{\vdL}_C$. In particular, it is $K(\pi,1)$, and its fundamental group is isomorphic to $\pi_1(\U_n(\Sigma))\times\Z$.
\end{proposition}
\begin{proof}
Let $F=V\oplus\R a\oplus\R b$ be as in \S\ref{sec: ears}, and let $R^{\rm ell}_C=\{\alpha+ma+hb~|~\alpha\in R,\ m,h\in\Z\}$, with $R$ of type $C_n$, and $G=\R a$. This is the marked extended affine root system of type $C^{(1,1)}_n$ \cite{Saito-EARS2}*{(2.4), Table 1}. Its image in $F/G$ is identified with $R^{\aff,{\rm re}}_C$ via $\alpha+hb\mapsto\alpha+h\delta$; in particular, it is reduced, as required in \cite{Saito-EARS2}*{(2.2)}. The proof of Proposition \ref{prop: saito} applies with one change. For $\tilde\alpha=\beta+ma$ with $\beta=\alpha+hb$, we have $\tilde\alpha^\vee=2\tilde\alpha/(\tilde\alpha,\tilde\alpha)$, and, since $a$ lies in the radical, $\tilde w_{\tilde\alpha}(u)=u-(u,\beta^\vee)\tilde\alpha$. Hence
$$
z_{x\circ\tilde w_{\tilde\alpha}}=z_x-\bigl((z_x,\beta)+m\bigr)\beta^\vee,
$$
so $\tilde w_{\tilde\alpha}$ acts as the reflection $\tau_{-m\beta^\vee}\sigma_\beta$ with respect to $H_{\beta,-m}+\iu H_{\beta,0}$. The composition of the reflections with respect to $H_{\beta,-m}+\iu H_{\beta,0}$ and $H_{\beta,0}+\iu H_{\beta,0}$ is $\tau_{-m\beta^\vee}$, so the image of the extended Weyl group is $W^{\rm daff}_C$. In particular, the kernel of $\widetilde W_{R^{\rm ell}_C}\to W_{R^{\rm ell}_C}$ \cite{Saito-EARS2}*{(2.6.1)} is generated by $\tau_{\delta/2}$.  The last claims follow from Theorem \ref{thm: X-kpi1-C} and Proposition \ref{prop: AC}.
\end{proof}

\subsection{}\label{sec: type C group}
The presentation of $\Ac^C_n$ that reflects this topology is the symmetric presentation of \cite{IS}*{Theorem 1 and Definition 5.2}. Its generators are $\Theta_{01}$, $\Theta_{02}$, $\Theta_{03}$, attached to three affine nodes, and $T_1,\dots,T_n$, attached to the nodes of the Coxeter diagram of type $C_n$. Each affine node is joined to the node of $T_1$ as the affine node of the affine diagram of type $\widetilde C_n$, and the relations are the braid relations of this diagram, the elliptic braid relations \cite{IS}*{(5.6)} if $n\geq 2$, and the centrality of
$$
\mathcal C=\Theta_{01}\Theta_{02}\Theta_{03}\Theta,\qquad\text{where}\quad \Theta=T_1\cdots T_{n-1}T_nT_{n-1}\cdots T_1.
$$
The element $\mathcal C$ corresponds to the generator of the center, that is, to the fiber class. Topologically, $\Theta_{01}$, $\Theta_{02}$, $\Theta_{03}$ and $T_n$ are meridians of the four fibers removed from $S^3$ to obtain $N_2$ (Remark \ref{rem: 4-link}), that is, loops of a strand around the four punctures of $\Sigma$; $T_1,\dots,T_{n-1}$ are crossings of strands; and $\Theta$ is a meridian of the fourth removed fiber followed by a loop of the first strand around the other strands. The centrality of $\mathcal C$, the product of the four meridians of a strand and of its loop around the other strands, expresses the fact that the Hopf fibration has Euler number one: a fiber is homologous, in the complement of finitely many other fibers, to the sum of their meridians. Eliminating $\Theta_{02}$ gives the presentation of \cite{IS}*{Proposition 5.6}, in which $\mathcal C$ appears only through its centrality; this is the center splitting of Proposition \ref{prop: AC}.

\subsection{}

The reflections of $W^{\rm daff}_C$ form five conjugacy classes (four if $n=1$): one for the roots $\pm\eps_j\pm\eps_k+h\delta$, and four for the roots $\pm2\eps_k+h\delta$, according to the point of $\torus[2]$ over which the reflection hyperplane lies, that is, to the four punctures of $\Sigma$. They correspond to $T_1,\dots,T_{n-1}$ and to $\Theta_{01}$, $\Theta_{02}$, $\Theta_{03}$, $T_n$, respectively. Imposing one quadratic relation for each class on $\C[\Ac^C_n]$ gives the generic double affine Hecke algebra of \cite{IS}, with five parameters (four if $n=1$) \cite{IS}*{Table 1}, which is Sahi's double affine Hecke algebra of type $(C^\vee_n,C_n)$ \cite{Sahi}, with $\mathcal C$ in the role of $q^{-1/2}$. By Proposition \ref{prop: AC}, it is a quotient of $\C[q^{\pm1/2}]\otimes\C[\pi_1(\U_n(\Sigma))]$, in accordance with its realization as the generalized double affine Hecke algebra of type $\widetilde D_4$ \cite{EGO}*{Proposition 3.3.2} (see also \cite{DM}).

These double affine Hecke algebra parameters have a skein-theoretic meaning. Let $\BSk^g_n(N_2)$ be the HOMFLY braid skein algebra of $\U^g_n(N_2)$, that is, the quotient of $\C[t^{\pm1}][\pi_1(\U^g_n(N_2))]=\C[t^{\pm1}][\Ac^C_n]$ by the skein relation $\sigma-\sigma^{-1}=t-t^{-1}$ at the crossings of strands. Label the removed fibers so that, for $k=1,2,3$,  $\Theta_{0k}$ is a braid  in which one strand runs once along a meridian of the $k$-th fiber, and $T_n$ is a braid  in which one strand runs once along a meridian of the fourth fiber.

\begin{proposition}\label{prop: type C skein}
The quotient of $\BSk^g_n(N_2)$ by the puncture relations
$$
\Theta_{0k}-\Theta_{0k}^{-1}=t_{0k}-t_{0k}^{-1},\quad 1\leq k\leq 3, \quad T_n-T_n^{-1}=t_n-t_n^{-1},
$$
is the generic double affine Hecke algebra of type $C_n$ of \cite{IS} with the fiber class $\mathcal C=q^{-1/2}$, that is, Sahi's double affine Hecke algebra of type $(C^\vee_n,C_n)$. 
\end{proposition}
\begin{proof}
By the above, the skein relation is the quadratic relation for $T_1,\dots,T_{n-1}$, and the puncture relations are the quadratic relations for $\Theta_{01}$, $\Theta_{02}$, $\Theta_{03}$ and $T_n$.
\end{proof}

In terms of the four-punctured sphere itself, Proposition \ref{prop: AC} identifies $\BSk^g_n(N_2)$ with $\C[\mathcal C^{\pm1}]\otimes\BSk_n(\Sigma)$, where $\BSk_n(\Sigma)$ is the HOMFLY braid skein algebra of $\Sigma\times[0,1]$. In the presentation of \cite{IS}*{Proposition 5.6}, the factor $\pi_1(\U_n(\Sigma))$ is generated by $\Theta_{01}$, $\Theta_{03}$ and $T_1,\dots,T_n$, and $\Theta_{02}=\mathcal C\nu$, where $\nu=\Theta_{01}^{-1}\Theta^{-1}\Theta_{03}^{-1}$ is a loop of a strand around the second puncture. Three of the puncture relations are therefore relations in $\BSk_n(\Sigma)$, while the fourth becomes $\mathcal C\nu-\mathcal C^{-1}\nu^{-1}=t_{02}-t_{02}^{-1}$. This is the source of the asymmetry of the usual presentation of the double affine Hecke algebra \cite{Sahi}, in which $q^{1/2}$ enters through a single generator; in $N_2$ it disappears. For $n=1$, the presentation above is that of \cite{BS18}*{(2.2)}; the four generators are the meridians, they satisfy the puncture relations, and their product is central (it is denoted $q$ there). This parallels the explanation in \cite{IR-heis} of the Morton--Samuelson relation at the marked point of the torus. For $n=1$, after the rescaling by $\iu$ of \cite{BS18}*{Remark 2.11}, the puncture relations correspond to the specialization of the boundary curves, which are central in the Kauffman bracket skein algebra of the four-punctured sphere \cite{BP00}*{Theorem 3}; this identifies the Kauffman bracket skein algebra with the spherical subalgebra, see \cite{Ter13} and \cite{BS18}*{Corollary 2.10}. 

At $q=1$, the spherical subalgebra is the coordinate ring of a $\GL_{2n}$-character variety of the four-punctured sphere \cite{CR24}*{Theorem 1.4}, which proves \cite{EGO}*{Conjecture 5.1.1} in type $\widetilde D_4$.
\section{The word problem}\label{sec: word}

\subsection{} A finitely generated group has \emph{solvable word problem} if there is an algorithm that decides whether a word in a finite set of generators and their inverses represents the identity. This property does not depend on the finite generating set, and it passes to finitely generated subgroups.

Garside's solution of the word problem for the braid groups \cite{Gar}, extended to all Artin groups of finite type in \cite{Del}*{(4.20)}, has three steps: multiplication by a power of the fundamental element $\Delta$ turns any word into a positive word; the defining relations are homogeneous, so equality in the monoid that they define is decidable; and this monoid embeds in the group \cite{Gar}*{Theorem 4}, \cite{Del}*{(4.14)}. The last step fails for the presentations of $\Ac_n$ and $\Ac^C_n$ discussed in this paper, whose monoids are not cancellative (Remarks \ref{rem: NC} and \ref{rem: wp-monoid}). We use instead the fibrations in the proof of Theorem \ref{thm: X-kpi1} and Theorem \ref{thm: X-kpi1-C} and the following basic transfer  properties (see, e.g. \cite{IR-heis}*{Lemma 7.1}). 
\begin{lemma}\label{lem: wp-extension}
Let $G$ be a finitely presented group.
\begin{enumerate}[label=(\roman*)]
\item If $N$ is a finitely generated normal subgroup of $G$ such that $N$ and $G/N$ have solvable word problem, then $G$ has solvable word problem.
\item If a subgroup of finite index of $G$ has solvable word problem, then $G$ has solvable word problem.
\end{enumerate}
\end{lemma}

\subsection{} The main result of this section is the following.

\begin{theorem}\label{thm: word}
The double affine Artin groups $\Ac_n$, $n\geq 2$, and $\Ac^C_n$, $n\geq 1$, have solvable word problem. 
\end{theorem}
\begin{proof}
For $m\geq 0$, let $P_m=\pi_1(\OO_m(\torus-\{0\}))$ and $Q_m=\pi_1(\OO_m(\Sigma))$. Forgetting the last point gives locally trivial fibrations $\OO_m(\torus-\{0\})\to\OO_{m-1}(\torus-\{0\})$ and $\OO_m(\Sigma)\to\OO_{m-1}(\Sigma)$ with aspherical bases, and whose fibers are the torus with $m$ points removed and the sphere with $m+3$ points removed, respectively. Therefore, $P_m$ and $Q_m$ are extensions of $P_{m-1}$ and $Q_{m-1}$ by free groups of finite rank, and $P_0$ and $Q_0$ are trivial. Since free groups have solvable word problem, Lemma \ref{lem: wp-extension}(i) shows by  induction on $m$ that all $P_m$ and $Q_m$ have solvable word problem.

In type $A$, by the proof of Theorem \ref{cor: cd}, $\pi_1(\SO_n(\torus))$ is isomorphic to a subgroup of finite index in $P_{n-1}$, so it has solvable word problem. Furthermore, $\pi_1(\SO_n(\torus))$  has index $n!$ in $\pi_1(\SU_n(\torus))$ and Lemma \ref{lem: wp-extension}(ii) implies that  $\pi_1(\SU_n(\torus))\cong\Ac_n/\<q\>$ has solvable word problem. We apply Lemma \ref{lem: wp-extension}(i) to \eqref{ses special-2} (see also Corollary \ref{cor: fund-gr}) to deduce that $\Ac_n$ has solvable word problem. 

In type $C$, the group $\pi_1(\U_n(\Sigma))$ contains $Q_n$ as a subgroup of index $n!$, so it has solvable word problem by Lemma \ref{lem: wp-extension}(ii). By Proposition \ref{prop: AC}, $\Ac^C_n\cong\pi_1(\U_n(\Sigma))\times\Z$, and the claim follows from Lemma \ref{lem: wp-extension}(i).
\end{proof}
The same argument, applied to \eqref{ses special-1}, to the coverings $\SU_n(\heis)\to\SU_n(\heis_r)$ of \S\ref{sec: r-heis}, and to the $(S^1)^n$-fibrations $\U^C_n(\heis_r)\to\U_n(\Sigma)$ in the proof of Theorem \ref{thm: X-kpi1-C}, shows that $\pi_1(\SU_n(\heis_r))$ and $\pi_1(\U^C_n(\heis_r))$ have solvable word problem.

\begin{remark}\label{rem: wp-typeC}
In type $C$, the word problem can also be solved by Garside's algorithm. Identify $\Sigma$ with the complement of three points in $\C$, and let $\mathfrak S_n$ act on $\OO_{n+3}(\C)$ by permuting the first $n$ points. The projection onto the last three points induces a locally trivial fibration $\mathfrak S_n\backslash\OO_{n+3}(\C)\to\OO_3(\C)$ with fiber $\U_n(\Sigma)$. Since $\OO_3(\C)$ is aspherical, $\pi_1(\U_n(\Sigma))$ embeds in $\pi_1(\mathfrak S_n\backslash\OO_{n+3}(\C))$, which is a subgroup of finite index of the Artin braid group $\pi_1(\U_{n+3}(\C))$. By Proposition \ref{prop: AC}, $\Ac^C_n$ embeds in $\pi_1(\U_{n+3}(\C))\times\Z$, whose word problem is solved by Garside's algorithm \cite{Gar}. Since braid groups are linear \cites{Big, Kra}, so is $\Ac^C_n$.
\end{remark}

\begin{remark}\label{rem: linear-A}
In type $A$,  since $C_1=A_1$, the group $\Ac_2$ is linear. For $n\geq 3$ it is not known whether $\Ac_n$ is linear. Its linearity would imply the linearity that of  $\pi_1(\U_n(\torus))$, which is open for $n\geq3$; the case $n=2$ is settled in \cite{GG}. Indeed, if $G$ is a linear group with Zariski closure $H$, then $Z(G)=G\cap Z(H)$, and $G/Z(G)$ embeds in the affine algebraic group $H/Z(H)$. Therefore, by Corollary \ref{cor: center} and \eqref{ses special-2}, the linearity of $\Ac_n$ implies the linearity of $\pi_1(\SU_n(\torus))$. On the other hand, the finite cover of Remark \ref{rem: sc-torus} induces a finite cover $\torus\times\SU_n(\torus)\to\U_n(\torus)$ with group of deck transformations $\torus[n]$. Therefore, $\Z^2\times\pi_1(\SU_n(\torus))$ is a subgroup of index $n^2$ in $\pi_1(\U_n(\torus))$, and $\pi_1(\U_n(\torus))$ is linear if $\pi_1(\SU_n(\torus))$ is linear.
\end{remark}

\begin{remark}\label{rem: wp-monoid}
The monoid defined by the Coxeter-type presentation of $\Ac_n$ \cite{IS}*{Definition 5.2, Theorem 5.19} is not cancellative either. Its generators are $T_1,\dots,T_{n-1}$, which satisfy the braid relations of type $A_{n-1}$, and $\Theta_{01}$, $\Theta_{02}$, $\Theta_{03}$, which satisfy no relations among themselves, each of them satisfying with $T_1,\dots,T_{n-1}$ the braid relations of the affine node of the affine Coxeter diagram of type $\widetilde A_{n-1}$. The remaining relations are $\mathcal Cg=g\mathcal C$ for every generator $g$, where $\mathcal C=\Theta_{01}\Theta_{02}\Theta_{03}T_{\sigma_\theta}$. Write $\mathcal C=\Theta_{01}u$. In $\Ac_n$ we have $u\Theta_{01}=\Theta_{01}^{-1}\mathcal C\Theta_{01}=\mathcal C$. In the monoid, both sides of the relations $\mathcal Cg=g\mathcal C$ are longer than $\mathcal C$, so the only relations that can be applied to words of the length of $\mathcal C$ are the braid relations. Under the substitution $\Theta_{0k}\mapsto\sigma_0$, $T_k\mapsto\sigma_k$, the braid relations hold in $\Waff$, so the image in $\Waff$ of a word is invariant under them. The two words map to $\sigma_0\sigma_\theta=\lambda_\theta$ and $\sigma_\theta\sigma_0=\lambda_{-\theta}$. Therefore, in the monoid we have $\Theta_{01}\cdot u\Theta_{01}=\Theta_{01}\cdot\mathcal C$ and
$u\Theta_{01}\neq\mathcal C$. In the terminology of Remark \ref{rem: NC}, $(\Theta_{01},u\Theta_{01},\mathcal C,1)$ is an NC-tuple. The same argument applies to the presentation of $\Ac^C_n$ in \S\ref{sec: type C group}, with $\Theta_{01}$, $\Theta_{02}$, $\Theta_{03}$ mapped to the affine simple reflection of $W^{\aff}_C$, for any positive form of the elliptic braid relations \cite{IS}*{(5.6)}.
\end{remark}

\begin{AI}
Claude Opus 5.5 was used for proofreading the manuscript and to revise the exposition.
\end{AI}


\begin{bibdiv}
\begin{biblist}[\normalsize]
\BibSpec{article}{%
+{}{\PrintAuthors} {author}
+{,}{ }{title}
+{.}{ \textit}{journal}
+{}{ \textbf} {volume}
+{}{ \PrintDatePV}{date}
+{,}{ no. }{number}
+{,}{ }{pages}
+{,}{ }{status}
+{.}{}{transition}
}

\BibSpec{book}{%
+{}{\PrintAuthors} {author}
+{,}{ \textit}{title}
+{.}{ }{series}
+{,}{ vol. } {volume}
+{,}{ \PrintEdition} {edition}
+{,}{ }{publisher}
+{,}{ }{place}
+{,}{ }{date}
+{,}{ }{status}
+{.}{}{transition}
}

\BibSpec{collection.article}{
+{}{\PrintAuthors} {author}
+{,}{ \textit}{title}
+{.}{ In: \textit}{conference}
+{,}{ }{pages}
+{.}{ }{series}
+{,}{ vol. } {volume}
+{,}{ }{publisher}
+{,}{ }{place}
+{,}{ }{date}
+{,}{ }{status}
+{.}{}{transition}
}


\bib{All-sing}{article}{
   author={Allcock, Daniel},
   title={Completions, branched covers, Artin groups, and singularity theory},
   journal={Duke Math. J.},
   volume={162},
   date={2013},
   number={14},
   pages={2645--2689},
   issn={0012-7094},
   review={\MR{3127810}},
   doi={10.1215/00127094-2380977},
}


 \bib{BS18}{article}{
    author={Berest, Yuri},
    author={Samuelson, Peter},
    title={Affine cubic surfaces and character varieties of knots},
    journal={J. Algebra},
    volume={500},
    date={2018},
    pages={644--690},
}


 \bib{Big}{article}{
    author={Bigelow, Stephen J.},
    title={Braid groups are linear},
    journal={J. Amer. Math. Soc.},
    volume={14},
    date={2001},
    number={2},
    pages={471--486},
    issn={0894-0347},
    review={\MR{1815219}},
    doi={10.1090/S0894-0347-00-00361-1},
 }


\bib{Brown}{book}{
   author={Brown, Kenneth S.},
   title={Cohomology of groups},
   series={Graduate Texts in Mathematics},
   volume={87},
   publisher={Springer-Verlag, New York-Berlin},
   date={1982},
   pages={x+306},
   isbn={0-387-90688-6},
   review={\MR{672956}},
}


\bib{BP00}{article}{
    author={Bullock, Doug},
    author={Przytycki, J\'ozef H.},
    title={Multiplicative structure of Kauffman bracket skein module quantizations},
    journal={Proc. Amer. Math. Soc.},
    volume={128},
    date={2000},
    number={3},
    pages={923--931},
}


\bib{CMS}{article}{
   author={Callegaro, Filippo},
   author={Moroni, Davide},
   author={Salvetti, Mario},
   title={The $K(\pi,1)$ problem for the affine Artin group of type $B_n$
   and its cohomology},
   journal={J. Eur. Math. Soc. (JEMS)},
   volume={12},
   date={2010},
   number={1},
   pages={1--22},
   issn={1435-9855},
   review={\MR{2578601}},
   doi={10.4171/JEMS/187},
}


\bib{CR24}{article}{
    author={Chalykh, Oleg},
    author={Ryan, Bradley},
    title={DAHAs of type $C^\vee C_n$ and character varieties},
    status={preprint, arXiv:2410.23456},
    date={2024},
}


\bib{CD}{article}{
   author={Charney, Ruth},
   author={Davis, Michael W.},
   title={The $K(\pi,1)$-problem for hyperplane complements associated to
   infinite reflection groups},
   journal={J. Amer. Math. Soc.},
   volume={8},
   date={1995},
   number={3},
   pages={597--627},
   issn={0894-0347},
   review={\MR{1303028}},
   doi={10.2307/2152924},
}



\bib{CP}{article}{
   author={Creager, Julia},
   author={Patel, Nirja},
   title={Classification of four-component rotationally symmetric rose
   links},
   journal={Rose-Hulman Undergrad. Math. J.},
   volume={18},
   date={2017},
   number={1},
   pages={Art. 8, 156--167},
   review={\MR{3721745}},
}


 \bib{DM}{article}{
    author={Dal Martello, Davide},
    title={Generic Hecke algebras in the infinite},
    status={preprint, arXiv:2510.08209},
    date={2025},
}


\bib{Del}{article}{
   author={Deligne, Pierre},
   title={Les immeubles des groupes de tresses g\'{e}n\'{e}ralis\'{e}s},
   language={French},
   journal={Invent. Math.},
   volume={17},
   date={1972},
   pages={273--302},
   issn={0020-9910},
   review={\MR{422673}},
   doi={10.1007/BF01406236},
}


\bib{EGO}{article}{
    author={Etingof, Pavel},
    author={Gan, Wee Liang},
    author={Oblomkov, Alexei},
    title={Generalized double affine Hecke algebras of higher rank},
    journal={J. Reine Angew. Math.},
    volume={600},
    date={2006},
    pages={177--201},
}



\bib{FN}{article}{
   author={Fadell, Edward},
   author={Neuwirth, Lee},
   title={Configuration spaces},
   journal={Math. Scand.},
   volume={10},
   date={1962},
   pages={111--118},
   issn={0025-5521},
   review={\MR{141126}},
   doi={10.7146/math.scand.a-10517},
}


 \bib{Gar}{article}{
    author={Garside, F. A.},
    title={The braid group and other groups},
    journal={Quart. J. Math. Oxford Ser. (2)},
    volume={20},
    date={1969},
    pages={235--254},
    issn={0033-5606},
    review={\MR{248801}},
    doi={10.1093/qmath/20.1.235},
 }


\bib{GP}{article}{
   author={Godelle, Eddy},
   author={Paris, Luis},
   title={Basic questions on Artin-Tits groups},
   conference={Configuration spaces},
      series={CRM Series},
      volume={14},
      publisher={Ed. Norm., Pisa},
   date={2012},
   pages={299--311},
   review={\MR{3203644}},
}


\bib{GG}{article}{
   author={Gon\c{c}alves, Daciberg Lima},
   author={Guaschi, John},
   title={Surface braid groups and coverings},
   journal={J. Lond. Math. Soc. (2)},
   volume={85},
   date={2012},
   number={3},
   pages={855--868},
   issn={0024-6107},
   review={\MR{2927811}},
   doi={10.1112/jlms/jdr071},
}


\bib{Got}{article}{
   author={Gottlieb, Daniel H.},
   title={A certain subgroup of the fundamental group},
   journal={Amer. J. Math.},
   volume={87},
   date={1965},
   pages={840--856},
}


\bib{holt2005handbook}{book}{
   author={Holt, Derek F.},
   author={Eick, Bettina},
   author={O'Brien, Eamonn A.},
   title={Handbook of computational group theory},
   series={Discrete Mathematics and its Applications (Boca Raton)},
   publisher={Chapman \& Hall/CRC, Boca Raton, FL},
   date={2005},
   pages={xvi+514},
   isbn={1-58488-372-3},
   review={\MR{2129747}},
   doi={10.1201/9781420035216},
}


\bib{Hum}{book}{
   author={Humphreys, James E.},
   title={Reflection groups and Coxeter groups},
   series={Cambridge Studies in Advanced Mathematics},
   volume={29},
   publisher={Cambridge University Press, Cambridge},
   date={1990},
   pages={xii+204},
   isbn={0-521-37510-X},
   review={\MR{1066460}},
   doi={10.1017/CBO9780511623646},
}



\bib{Ion}{article}{
   author={Ion, Bogdan},
   title={Involutions of double affine Hecke algebras},
   journal={Compositio Math.},
   volume={139},
   date={2003},
   number={1},
   pages={67--84},
   issn={0010-437X},
   review={\MR{2024965}},
   doi={10.1023/B:COMP.0000005078.39268.8d},
}


\bib{IR-heis}{article}{
   author={Ion, Bogdan},
   author={Roller, Eve},
  title = {Nil Seifert manifolds and $K(\pi,1)$ spaces for double affine braid groups of type $\GL_n$},  
  journal={},
  volume={}, 
  date = {2025},
  number={}, 
  pages={28 pg.}, 
  status={arXiv: 2612.17956},
}

\bib{IS}{article}{
   author={Ion, Bogdan},
   author={Sahi, Siddhartha},
   title={Double affine Hecke algebras and congruence groups},
   journal={Mem. Amer. Math. Soc.},
   volume={268},
   date={2020},
   number={1305},
   pages={xi+90 pp},
   doi={10.1090/memo/1305},
}



\bib{JS}{article}{
   author={Jankiewicz, Kasia},
   author={Schreve, Kevin},
   title={The $K(\pi,1)$-conjecture implies the center conjecture for Artin
   groups},
   journal={J. Algebra},
   volume={615},
   date={2023},
   pages={455--463},
   issn={0021-8693},
   review={\MR{4511347}},
   doi={10.1016/j.jalgebra.2022.10.024},
}


\bib{JN}{book}{
   author={Jankins, Mark},
   author={Neumann, Walter D.},
   title={Lectures on Seifert manifolds},
   series={Brandeis Lecture Notes},
   volume={2},
   publisher={Brandeis University, Waltham, MA},
   date={1983},
   pages={i+84+27},
   review={\MR{0741334}},
}


\bib{Kac}{book}{
   author={Kac, Victor G.},
   title={Infinite-dimensional Lie algebras},
   edition={3},
   publisher={Cambridge University Press, Cambridge},
   date={1990},
   pages={xxii+400},
   isbn={0-521-37215-1},
   isbn={0-521-46693-8},
   review={\MR{1104219}},
   doi={10.1017/CBO9780511626234},
}


 \bib{Kra}{article}{
    author={Krammer, Daan},
    title={Braid groups are linear},
    journal={Ann. of Math. (2)},
    volume={155},
    date={2002},
    number={1},
    pages={131--156},
    issn={0003-486X},
    review={\MR{1888796}},
    doi={10.2307/3062152},
}


\bib{Looij-ell}{article}{
   author={Looijenga, Eduard},
   title={Root systems and elliptic curves},
   journal={Invent. Math.},
   volume={38},
   date={1976/77},
   number={1},
   pages={17--32},
   issn={0020-9910},
   review={\MR{466134}},
   doi={10.1007/BF01390167},
}


\bib{Looij-gen}{article}{
   author={Looijenga, Eduard},
   title={Invariant theory for generalized root systems},
   journal={Invent. Math.},
   volume={61},
   date={1980},
   number={1},
   pages={1--32},
   review={\MR{0587331}},
}


\bib{McS}{article}{
   author={McCammond, Jon},
   author={Sulway, Robert},
   title={Artin groups of Euclidean type},
   journal={Invent. Math.},
   volume={210},
   date={2017},
   pages={231--282},
   issn={0020-9910},
   doi={10.1007/s00222-017-0728-2},
}


\bib{Mer82}{article}{
   author={M\'{e}rindol, J.-Y.},
   title={Les singularit\'{e}s simples elliptiques, leurs d\'{e}formations,
   les surfaces de del Pezzo et les transformations quadratiques},
   language={French},
   journal={Ann. Sci. \'{E}cole Norm. Sup. (4)},
   volume={15},
   date={1982},
   number={1},
   pages={17--44},
   issn={0012-9593},
   review={\MR{672474}},
}


\bib{Oko}{article}{
   author={Okonek, Christian},
   title={Das $K(\pi ,\,1)$-Problem f\"ur die affinen Wurzelsysteme vom Typ
   $A_{n}$,$C_{n}$},
   language={German},
   journal={Math. Z.},
   volume={168},
   date={1979},
   number={2},
   pages={143--148},
   issn={0025-5874},
   review={\MR{0544701}},
   doi={10.1007/BF01214192},
}


\bib{OAI-Artin}{article}{
   author={OpenAI},
   title={Harmonic heights and the Artin $K(\pi,1)$ conjecture},
   status={OpenAI Math Release preprint, \href{https://github.com/openai/math/blob/main/preprints/Harmonic-heights-and-the-Artin-K-pi-1-conjecture-September-23-2026/paper.pdf}{version of September 23, 2026}; main result formalized in Lean},
   date={2026},
   journal={},
   pages={62 pg.}, 
}


\bib{PaoSal}{article}{
   author={Paolini, Giovanni},
   author={Salvetti, Mario},
   title={Proof of the $K(\pi,1)$ conjecture for affine Artin groups},
   journal={Invent. Math.},
   volume={224},
   date={2021},
   number={2},
   pages={487--572},
   issn={0020-9910},
   review={\MR{4243019}},
   doi={10.1007/s00222-020-01016-y},
}


\bib{Pin74}{book}{
   author={Pinkham, Henry C.},
   title={Deformations of algebraic varieties with $G_{m}$ action},
   series={Ast\'{e}risque, No. 20},
   publisher={Soci\'{e}t\'{e} Math\'{e}matique de France, Paris},
   date={1974},
   pages={i+131},
   review={\MR{376672}},
}


\bib{R-thesis}{book}{
   author={Roller, Evelyn},
   title={The Braid Skein Algebra of the Heisenberg Manifold},
   publisher={Thesis (Ph.D.)--University of Pittsburgh},
   note={ProQuest LLC, Ann Arbor, MI},
   date={2025},
   pages={96},
   isbn={9798314867921},
}


\bib{Sahi}{article}{
    author={Sahi, Siddhartha},
    title={Nonsymmetric Koornwinder polynomials and duality},
    journal={Ann. of Math. (2)},
    volume={150},
    date={1999},
    number={1},
    pages={267--282},
}


\bib{Saito-EARS1}{article}{
	author={Saito, Kyoji}, 
	title={Extended affine root systems. I. Coxeter transformations},
	journal={Publ. Res. Inst. Math. Sci.}, volume={21}, 
	date={1985}, 
	pages={75--179},
}


\bib{Saito-EARS2}{article}{
	author={Saito, Kyoji}, 
	title={Extended affine root systems. II. Flat invariants},
  	journal={Publ. Res. Inst. Math. Sci.}, volume={26}, 
	date={1990}, 
	pages={15--78},
}


\bib{Saito-OWR}{article}{
   author={Saito, Kyoji},
   title={Elliptic reflection arrangements (joint with Y. Saito and T. Ishibe)},
   journal={Oberwolfach Rep.},
   volume={18},
   date={2021},
   number={1, Report No. 5/2021},
   pages={249--253},
}


\bib{Saito-NC}{article}{
   author={Saito, Kyoji},
   title={Second homotopy classes associated with non-cancellative monoids},
   year={2023},
   pages={68 pg.},
   status={arXiv:2312.16951},
}

\bib{SS09}{article}{
   author={Saito, Yoshihisa},
   author={Shiota, Midori},
   title={On Hecke algebras associated with elliptic root systems and the
   double affine Hecke algebras},
   journal={Publ. Res. Inst. Math. Sci.},
   volume={45},
   date={2009},
   number={3},
   pages={845--905},
   issn={0034-5318},
   review={\MR{2569569}},
   doi={10.2977/prims/1249478967},
}

\bib{scott}{article}{
   author={Scott, Peter},
   title={The geometries of $3$-manifolds},
   journal={Bull. London Math. Soc.},
   volume={15},
   date={1983},
   number={5},
   pages={401--487},
   issn={0024-6093},
   review={\MR{0705527}},
   doi={10.1112/blms/15.5.401},
}


\bib{Ter13}{article}{
    author={Terwilliger, Paul},
    title={The universal Askey-Wilson algebra and DAHA of type $(C_1^\vee,C_1)$},
    journal={SIGMA Symmetry Integrability Geom. Methods Appl.},
    volume={9},
    date={2013},
    pages={Paper 047, 40},
}


\bib{lek-thesis}{book}{
   author={van der Lek, Harm},
   title={The homotopy type of complex hyperplane complements},
   publisher={Thesis (Ph.D.)--Katholieke Universiteit Nijmegen},
   date={1983},
   pages={146},
}

\bib{Walsh}{book}{
   author={Walsh, Genevieve Shearin},
   title={Great circle links in the three-sphere},
   publisher={Thesis (Ph.D.)--University of California, Davis},
   date={2003},
   pages={(no paging)},
   review={\MR{2717125}},
}

\bib{Yam00}{article}{
   author={Yamada, Hiroshi},
   title={Elliptic root system and elliptic Artin group},
   journal={Publ. Res. Inst. Math. Sci.},
   volume={36},
   date={2000},
   number={1},
   pages={111--138},
   issn={0034-5318},
   review={\MR{1749016}},
   doi={10.2977/prims/1195143228},
}



\end{biblist}
\end{bibdiv}
\end{document}